\documentclass[11pt]{article}
\usepackage[utf8]{inputenc}
\usepackage[english]{babel}
\usepackage{amssymb,amsmath,mathtools}
\usepackage{amsthm}
\usepackage{cite}
\usepackage{booktabs,array,enumitem,placeins,needspace}
\usepackage[hidelinks]{hyperref}
\makeatletter
\def\@cite#1#2{\leavevmode\cite@adjust\mbox{\citeleft{#1\if@tempswa\@safe@activesfalse\citemid{#2}\fi\spacefactor\@m}\citeright}\@restore@auxhandle}
\makeatother
\let\OLDthebibliography\thebibliography
\renewcommand\thebibliography[1]{
  \OLDthebibliography{#1}
  \setlength{\parskip}{0pt}
  \setlength{\itemsep}{0pt plus 0.3ex}
}
\makeatletter
\renewcommand{\pod}[1]{\if@display\mkern18mu\else\mkern8mu\fi(#1)}
\makeatother

\theoremstyle{definition}
\newtheorem{definition}{Definition}
\newtheorem{remark}{Remark}

\theoremstyle{plain}
\newtheorem{proposition}{Proposition}
\newtheorem{theorem}{Theorem}
\newtheorem{lemma}{Lemma}
\newtheorem{corollary}{Corollary}
\newtheorem{mainthm}{Theorem}
\newtheorem{maincor}[mainthm]{Corollary}

\newcommand{\Z}{\mathbb{Z}}
\newcommand{\Q}{\mathbb{Q}}
\newcommand{\R}{\mathbb{R}}
\newcommand{\GL}{\operatorname{GL}}
\newcommand{\Aut}{\operatorname{Aut}}
\newcommand{\Soc}{\operatorname{Soc}}
\newcommand{\Fix}{\operatorname{Fix}}
\newcommand{\tr}{\operatorname{tr}}
\newcommand{\rk}{\operatorname{rk}}
\newcommand{\diag}{\operatorname{diag}}
\newcommand{\Nn}{\operatorname{N}}
\newcommand{\Hol}{\operatorname{Hol}}
\newcommand{\lam}{\lambda}
\newcommand{\Gam}{\Gamma}
\newcommand{\Qq}{\mathcal{Q}}
\newcommand{\Pp}{\mathrm{T}_{2}(\Z)}
\newcommand{\Om}{\Omega}
\newcommand{\Dinf}{D_{\infty}}
\newcommand{\Vd}{V_{4}^{\mathrm{d}}}
\newcommand{\Va}{V_{4}^{\mathrm{a}}}
\newcommand{\C}[1]{\mathcal{C}_{#1}}
\newcommand{\wg}[1]{\mathsf{#1}}
\newcommand{\Lt}[2]{L_{#1}(#2)}
\newcommand{\tri}[1]{\Delta(#1)}
\newcommand{\ind}[2]{\lvert #1:#2\rvert}

\newcommand{\tabsetup}{\small\renewcommand{\arraystretch}{1.2}}

\begin{document}

\title{Classification of braces with non-trivial socle\\ on the free abelian group of rank 2}
\author{Baojun Li, Timur Nasybullov, Igor Novikov}
\date{}
\maketitle

\begin{abstract}
If $A=(A,+,\circ)$ is a brace with $(A,+)=\mathbb{Z}^{2}$, then the multiplication in $A$ is given by the rule $a\circ b=a+\lambda_ab$, where $a\mapsto\lambda_{a}$ is a map from $\mathbb{Z}^{2}$ to ${\rm GL}_{2}(\mathbb{Z})$ depending on $A$. Not every map $a\mapsto\lambda_{a}$ gives a brace, and different maps can give isomorphic braces. The vectors $a$ with $\lambda_{a}=I$ form the socle of $A$, a subgroup of $\mathbb{Z}^{2}$ of rank $0$, $1$ or $2$. In the present paper we classify up to isomorphism all braces on $\mathbb{Z}^{2}$ with non-trivial socle. If the socle has rank two, then there are exactly sixteen braces. If the socle has rank one, then there are three infinite families, which we give by explicit normal forms and separate by a complete set of invariants. We also determine the multiplicative groups of all these braces, each of which is isomorphic to a wallpaper group. As a consequence we obtain the list of $\lambda$-homomorphic braces on $\mathbb{Z}^{2}$ up to isomorphism, which refines the description of such braces by pairs of matrices done by Nasybullov and Novikov in 2025.


\end{abstract}

\section{Introduction}\label{sec:intro}

\subsection{Braces and the classification problem}\label{subsec:background}

The Yang--Baxter equation first appeared in mathematical physics \cite{Baxter,Yang}, and
Drinfeld \cite{Drinfeld} proposed the study of its \emph{set-theoretic solutions}, that is, of
maps $r\colon X\times X\to X\times X$ with $r_{12}r_{23}r_{12}=r_{23}r_{12}r_{23}$ on
$X\times X\times X$, where $r_{12}=r\times\mathrm{id}_{X}$ and $r_{23}=\mathrm{id}_{X}\times r$.
The non-degenerate involutive solutions were studied by Etingof, Schedler and Soloviev
\cite{ESS} and by Gateva-Ivanova and Van den Bergh \cite{GIVdB}, and the non-involutive ones by
Lu, Yan and Zhu \cite{LYZ} and by Soloviev \cite{Soloviev}. Rump \cite{Rump-radical} introduced
braces to describe the non-degenerate involutive solutions. In the form given by Ced\'o,
Jespers and Okni\'nski \cite{CJO}, a brace is an abelian group $(A,+)$ with a second group
operation $\circ$ such that $a\circ(b+c)=(a\circ b)-a+(a\circ c)$ for all $a,b,c\in A$.
Guarnieri and Vendramin \cite{GV} dropped the condition that $(A,+)$ is abelian. Every
resulting \emph{skew brace} gives a non-degenerate bijective solution, and every such solution
is obtained from a skew brace on its structure group \cite{ESS,GV,LV19,LYZ,Soloviev}, see also
the surveys \cite{Cedo-survey,Vendramin-survey} and the problems \cite{Vendramin-problems}.

Skew braces are connected with knot theory. Bardakov and Nasybullov used solutions of the
Yang--Baxter equation to construct representations of (virtual) braid groups
\cite{BN-AL20,BN-braids} and invariants of virtual knots and links \cite{BN-AL20,BN-knots}, the
solutions defined by skew braces are biquandles \cite{Vendramin-problems}, and colourings by
skew braces give knot invariants \cite{CN}. Skew braces are also related to radical rings
\cite{Rump-radical}, regular subgroups of holomorphs \cite{Bachiller,GV}, Hopf--Galois
structures \cite{Childs18,ST23} and \cite[Appendix]{SV18}, triply factorised groups
\cite{BBER22} and \cite[Section~2.2]{SV18}, factorisations of groups \cite{JKVV19},
Rota--Baxter operators \cite{BG22,CS23} and crystallographic groups \cite{LSZ26,Rump-cofinite},
and their algebraic properties are studied, for example, in papers
\cite{Byott15,CSV19,GN21,JVV23,KSV21,LNZ25,Nasybullov19,Smoktunowicz18}.

A basic problem of the theory is to classify the (skew) braces with a given additive group
$G$. They correspond to the regular subgroups of the holomorph $\Hol(G)$ up to conjugation by
$\Aut(G)$ \cite[Proposition~2.3]{Bachiller16}, \cite[Theorem~4.2 and Proposition~4.3]{GV}, and
they parametrise Hopf--Galois structures \cite[Appendix]{SV18}. A related question asks which
groups are multiplicative groups of braces \cite{Bachiller16,Vendramin-problems}. In the finite
case, Rump classified the braces with cyclic additive groups \cite{Rump-cyclic,Rump-cyclicII},
Bachiller the braces of order $p^{2}$ and $p^{3}$ \cite{Bachiller}, Nejabati Zenouz the skew
braces of Heisenberg type of order $p^{3}$ \cite{NZ19}, and Acri and Bonatto the skew braces of
order $pq$ \cite{AB20}, and they enumerated those of order $p^{2}q$ \cite{AB22}. Skew braces of
small order were enumerated by computer \cite{GV,BNY20}. Much less is known in the infinite
case. On $\Z$ there are exactly two braces, given by $a\circ b=a+b$ and $a\circ b=a+(-1)^{a}b$
\cite[proof of Proposition~6]{Rump-cyclic}, the skew braces with infinite cyclic multiplicative
group were determined by Stefanello and Trappeniers \cite{ST23b}, and Hanaki, Sakata and
Yoshino found the ten skew braces whose additive group is infinite dihedral \cite{HSY26}.

The next natural case is $(A,+)=\Z^{n}$. Bardakov, Neshchadim and Yadav \cite{BNY22}
introduced the \emph{\mbox{$\lambda$-homomorphic}} skew braces, for which the map $a\mapsto\lam_{a}$
is also a homomorphism of the additive group, and studied such braces on $\Z^{2}$ with cyclic
image of $\lam$. In paper \cite{NN25} two of the present authors determined all pairs of
matrices $\varphi,\psi\in\GL_{2}(\Z)$ for which the operation
\begin{equation}\label{eq:NNlaw}
  a\circ b=a+\varphi^{a_{1}}\psi^{a_{2}}b
\end{equation}
defines a \mbox{$\lambda$-homomorphic} brace on $\Z^{2}$, where $a=(a_{1},a_{2})$ and $b$ are column
vectors. Rump \cite{Rump-cofinite} showed that a brace on $\Z^{n}$ whose socle has rank $n$ has
a crystallographic multiplicative group, and determined which of the seventeen wallpaper
groups occur for $n=2$. Lutowski, Szczepa\'nski and Zamojska-Dzienio \cite{LSZ26} proved that
the braces with a given crystallographic multiplicative group correspond to the orbits of a
finite group on certain bijective cocycles \cite[Theorem~4.4]{LSZ26}, and enumerated these
braces by computer for $n\le6$. For $n=2$ there are exactly sixteen of them, and
\cite[Table~7.3]{LSZ26} gives their number for each wallpaper group and each quotient
$\Z^{2}/\Soc(A)$. Recently, Rump \cite{Rump-noncofinite} classified the braces on $\Z^{2}$ whose
socle has rank one: they form six infinite sequences, and Rump also determined their
multiplicative groups and the corresponding flat affine manifolds.

The list of paper \cite{NN25} is an infinite list of pairs of matrices, not of braces, and it
does not say which pairs give isomorphic braces. The braces on $\Z^{2}$ whose socle does not
have rank two are studied systematically neither in paper \cite{LSZ26} nor in paper
\cite{Rump-cofinite}, although they exist \cite[Example~3]{Rump-cofinite}. Thus two questions
arise: (Q1) which pairs $(\varphi,\psi)$ from paper \cite{NN25} define isomorphic braces,
and (Q2) how to describe the braces on $\Z^{2}$ whose socle does not have rank two.

\subsection{Contribution and main results}\label{subsec:contribution}

In the present paper we classify the braces on $\Z^{2}$ whose socle has rank two or one. For
both ranks we list all braces up to isomorphism by explicit normal forms, give invariants
that separate them, and determine their multiplicative groups. This answers (Q1) completely,
and (Q2) for socle of rank one. The method is the socle correspondence: a brace on
$\Z^{2}$ is the same as a subgroup $\Gam\le\GL_{2}(\Z)$, a \mbox{$\Gam$-invariant} subgroup
$L\le\Z^{2}$ and a bijective cocycle $\Gam\to\Z^{2}/L$. If the socle has rank two, then $\Gam$
is finite, and if it has rank one, then $\Gam$ preserves a line. The case of trivial socle, in
which $\lam$ is injective, remains open.

This research was carried out independently of papers \cite{LSZ26} and \cite{Rump-noncofinite},
and our methods are different from theirs. In paper \cite{LSZ26} the sixteen braces with socle
of rank two were first found by computer, with the multiplicative group fixed. In paper
\cite{Rump-noncofinite} the braces with socle of rank one are found by direct computations with
the matrices $\lam_{a}$ in a basis adapted to the socle, and their multiplicative groups are
studied through factorisations into two infinite cyclic subgroups. We fix instead the linear
image $\Gam$ and the socle $L$ and classify the bijective cocycles $\Gam\to\Z^{2}/L$ by hand,
using presentations of $\Gam$ and the action of its normaliser. This treats both ranks in the
same way, and it gives a normal form, the invariants and the multiplicative group of each brace,
a structural reason for the absence of each wallpaper group that does not occur, and the braces
defined by each case of the theorem of paper \cite{NN25}. Our results agree with
\cite[Table~7.3]{LSZ26} and with \cite[Theorems~1, 3 and~4]{Rump-noncofinite}.

\paragraph{Notation.}
Elements of $\Z^{2}$ are column vectors. In the text we write $a=(a_{1},a_{2})$ for the column
vector with entries $a_{1},a_{2}$, and $e_{1},e_{2}$ is the standard basis. We use the matrices
\[
  R=\begin{pmatrix*}[r]1&0\\0&-1\end{pmatrix*},\quad
  W=\begin{pmatrix*}[r]0&1\\1&0\end{pmatrix*},\quad
  U=\begin{pmatrix*}[r]1&1\\0&1\end{pmatrix*},\quad
  J=\begin{pmatrix*}[r]0&-1\\1&0\end{pmatrix*},\quad
  \Om=\begin{pmatrix*}[r]0&-1\\1&-1\end{pmatrix*}
\]
and the groups $C_{3}=\langle\Om\rangle$, $C_{4}=\langle J\rangle$, $\Vd=\{\pm I,\pm R\}$,
$\Va=\{\pm I,\pm W\}$ and $D_{4}=\langle J,R\rangle$. Congruences between integer vectors or
integer matrices modulo $n$ are meant entrywise, and $\Z v$ is the subgroup generated by
$v\in\Z^{2}$. For $n\ge1$ and $c_{1},c_{2}\in\Z$ with $\gcd(c_{1},c_{2},n)=1$,
\[
  \Lt{n}{c_{1},c_{2}}=\{a\in\Z^{2}:\ c_{1}a_{1}+c_{2}a_{2}\equiv0\pmod n\}
\]
is a subgroup of index $n$, and $nL=\{na:a\in L\}$ for a subgroup $L\le\Z^{2}$. For subgroups
$L'\subseteq L$ of $\Z^{2}$ with $L/L'$ finite we write $\ind{L}{L'}$ for the index, and for
$t\in\Z$ we put $\tri{t}=t(t-1)/2$. Table~\ref{tab:rank2} uses the maps
$\Lambda,\Lambda'\colon\Z\to\GL_{2}(\Z)$ and $\theta\colon\Z^{2}\to\{0,1,2,3\}$ given by
\begin{gather*}
  \Lambda(t)=I,\ R,\ -R,\ -I\quad\text{and}\quad\Lambda'(t)=I,\ W,\ -W,\ -I\quad
  \text{for}\quad t\equiv0,\ 1,\ 2,\ 3\pmod4,\\
  \theta(a)=0,\ 1,\ 2,\ 3\quad\text{for}\quad a\equiv(0,0),\ (1,0),\ (1,1),\ (0,1)\pmod2 .
\end{gather*}
For a brace $A$ on $\Z^{2}$ we write $A^{\circ}=(\Z^{2},\circ)$ for the multiplicative group,
$\Soc(A)=\{a:\lam_{a}=I\}$ for the \emph{socle}, $\Gam_{A}=\{\lam_{a}:a\in\Z^{2}\}$ for the
\emph{linear image}, $\Fix(A)$ for the \emph{fixator}, that is, the set of vectors fixed by all
$\lam_{a}$, and $A^{2}$ for the subgroup generated by all vectors $\lam_{a}b-b$. Wallpaper
groups are denoted by their international symbols $\wg{p1},\wg{p2},\dots,\wg{p6m}$. Each row
of Tables~\ref{tab:rank2} and~\ref{tab:rank1} gives a brace by $\lam_{a}$, and
$a\circ b=a+\lam_{a}b$. For example, $\C{2}$ is the brace $a\circ b=a+(-1)^{a_{2}}b$.

\begin{table}[htbp]
\centering\tabsetup
\begin{tabular}{@{}lllllll@{}}
\toprule
Brace & $\Gam_{A}$ & $\Soc(A)$ & $\lam_{a}$ & $A^{2}$ & $\Fix(A)$ & $A^{\circ}$\\
\midrule
$\C{1}$ & $\{I\}$ & $\Z^{2}$ & $I$ & $0$ & $\Z^{2}$ & $\wg{p1}$\\
$\C{2}$ & $\{\pm I\}$ & $\Lt{2}{0,1}$ & $(-I)^{a_{2}}$ & $2\Z^{2}$ & $0$ & $\wg{p2}$\\
$\C{3}$ & $\langle R\rangle$ & $\Lt{2}{1,0}$ & $R^{a_{1}}$ & $2\Z e_{2}$ & $\Z e_{1}$ & $\wg{pg}$\\
$\C{4}$ & $\langle R\rangle$ & $\Lt{2}{0,1}$ & $R^{a_{2}}$ & $2\Z e_{2}$ & $\Z e_{1}$ & $\wg{pm}$\\
$\C{5}$ & $\langle R\rangle$ & $\Lt{2}{1,1}$ & $R^{a_{1}+a_{2}}$ & $2\Z e_{2}$ & $\Z e_{1}$ & $\wg{cm}$\\
$\C{6}$ & $\langle W\rangle$ & $\Lt{2}{1,1}$ & $W^{a_{1}+a_{2}}$ & $\Z(1,-1)$ & $\Z(1,1)$ & $\wg{pg}$\\
$\C{7}$ & $C_{3}$ & $\Lt{3}{1,1}$ & $\Om^{a_{1}+a_{2}}$ & $\Lt{3}{1,1}$ & $0$ & $\wg{p3}$\\
$\C{8}$ & $\Vd$ & $2\Z^{2}$ & $(-I)^{a_{1}}R^{a_{2}}$ & $2\Z^{2}$ & $0$ & $\wg{pmg}$\\
$\C{9}$ & $\Vd$ & $2\Z^{2}$ & $R^{a_{1}}(-I)^{a_{2}}$ & $2\Z^{2}$ & $0$ & $\wg{pgg}$\\
$\C{10}$ & $\Vd$ & $2\Z^{2}$ & $R^{a_{1}}(-R)^{a_{2}}$ & $2\Z^{2}$ & $0$ & $\wg{pgg}$\\
$\C{11}$ & $\Vd$ & $2\Z^{2}$ & $(-R)^{a_{1}}R^{a_{2}}$ & $2\Z^{2}$ & $0$ & $\wg{pmm}$\\
\midrule
$\C{12}$ & $C_{4}$ & $2\Z^{2}$ & $J^{\theta(a)}$ & $\Lt{2}{1,1}$ & $0$ & $\wg{p4}$\\
$\C{13}$ & $\Vd$ & $\Lt{4}{0,1}$ & $\Lambda(a_{2})$ & $2\Z^{2}$ & $0$ & $\wg{pmg}$\\
$\C{14}$ & $\Vd$ & $\Lt{4}{2,1}$ & $\Lambda(2a_{1}+a_{2})$ & $2\Z^{2}$ & $0$ & $\wg{cmm}$\\
$\C{15}$ & $\Va$ & $\Lt{4}{1,-1}$ & $\Lambda'(a_{1}-a_{2})$ & $\Lt{2}{1,1}$ & $0$ & $\wg{pgg}$\\
$\C{16}$ & $D_{4}$ & $2\Lt{2}{1,1}$ & Table~\ref{tab:d4} & $\Lt{2}{1,1}$ & $0$ & $\wg{p4g}$\\
\bottomrule
\end{tabular}
\caption{The sixteen braces on $\Z^{2}$ with socle of rank two. The braces
$\C{1},\dots,\C{11}$ are \mbox{$\lambda$-homomorphic}, and $\C{12},\dots,\C{16}$ are not.}
\label{tab:rank2}
\end{table}

\needspace{4\baselineskip}
The main results of the paper are the following statements.
\nopagebreak
\begin{mainthm}[Socle of rank two]\label{thm:A}
Let $A$ be a brace on $\Z^{2}$ with $\rk\Soc(A)=2$. Then $A$ is isomorphic to exactly one of
the sixteen braces $\C{1},\dots,\C{16}$ of Table~\ref{tab:rank2}.
\end{mainthm}

\begin{table}[htbp]
\centering\tabsetup\setlength{\tabcolsep}{4.5pt}
\begin{tabular}{@{}lcccccccc@{}}
\toprule
Class of $a$ & $(0,0,0)$ & $(1,0,1)$ & $(1,1,2)$ & $(0,1,1)$ & $(0,1,3)$ & $(1,0,3)$ & $(0,0,2)$ & $(1,1,0)$\\
\midrule
$\lam_{a}$ & $I$ & $J$ & $-I$ & $J^{3}$ & $R$ & $-R$ & $W$ & $-W$\\
\bottomrule
\end{tabular}
\caption{The brace $\C{16}$. The class of $a$ in $\Z^{2}/2\Lt{2}{1,1}$ is determined by the
residues of $a_{1}$ and $a_{2}$ modulo $2$ and of $a_{1}+a_{2}$ modulo $4$, listed in the first
row.}
\label{tab:d4}
\end{table}

\begin{table}[htbp]
\centering\tabsetup\setlength{\tabcolsep}{4pt}
\begin{tabular}{@{}lllllll@{}}
\toprule
Brace & $\Gam_{A}$ & $\Soc(A)$ & $\lam_{a}$ & $A^{2}$ & $\Fix(A)$ & $A^{\circ}$\\
\midrule
$\mathrm{I}_{k}$ & $\langle U^{k}\rangle$ & $\Z e_{1}$ & $U^{ka_{2}}$ & $k\Z e_{1}$ & $\Z e_{1}$ & $\wg{p1}$\\[2pt]
$\mathrm{II}_{k,0}$, $k$ odd & $\langle U^{k},R\rangle$ & $\Z e_{1}$ &
  $\begin{cases}U^{ka_{2}/2}, & a_{2}\ \text{even}\\ U^{k(a_{2}-1)/2}R, & a_{2}\ \text{odd}\end{cases}$
  & $k\Z e_{1}\oplus2\Z e_{2}$ & $\Z e_{1}$ & $\wg{cm}$\\[7pt]
$\mathrm{II}_{k,0}$, $k$ even & $\langle U^{k},R\rangle$ & $\Z e_{1}$ &
  $\begin{cases}U^{ka_{2}/2}, & a_{2}\ \text{even}\\ U^{k(a_{2}-1)/2}R, & a_{2}\ \text{odd}\end{cases}$
  & $k\Z e_{1}\oplus2\Z e_{2}$ & $\Z e_{1}$ & $\wg{pm}$\\[7pt]
$\mathrm{II}_{k,1}$, $k$ even & $\langle U^{k},RU\rangle$ & $\Z e_{1}$ &
  $\begin{cases}U^{ka_{2}/2}, & a_{2}\ \text{even}\\ U^{k(a_{2}-1)/2}RU, & a_{2}\ \text{odd}\end{cases}$
  & $\Lt{2k}{2,1}$ & $\Z e_{1}$ & $\wg{pg}$\\[7pt]
$\mathrm{III}_{k,0}$ & $\langle U^{k},R\rangle$ & $2\Z e_{1}$ &
  $\begin{cases}U^{ka_{2}}, & a_{1}+k\tri{a_{2}}\ \text{even}\\ U^{k(a_{2}-1)}R, & \text{otherwise}\end{cases}$
  & $k\Z e_{1}\oplus2\Z e_{2}$ & $\Z e_{1}$ & $\wg{pg}$\\[7pt]
$\mathrm{III}_{k,1}$ & $\langle U^{k},R\rangle$ & $2\Z e_{1}$ &
  $\begin{cases}U^{ka_{2}}, & a_{1}+a_{2}+k\tri{a_{2}}\ \text{even}\\ U^{k(a_{2}-1)}R, & \text{otherwise}\end{cases}$
  & $k\Z e_{1}\oplus2\Z e_{2}$ & $\Z e_{1}$ & $\wg{cm}$\\
\bottomrule
\end{tabular}
\caption{The braces on $\Z^{2}$ with socle of rank one. Here $k\ge1$ throughout.}
\label{tab:rank1}
\end{table}

\begin{mainthm}[Socle of rank one]\label{thm:B}
Let $A$ be a brace on $\Z^{2}$ with $\rk\Soc(A)=1$. Then $A$ is isomorphic to exactly one of
the braces $\mathrm{I}_{k}$, $\mathrm{II}_{k,j}$ and $\mathrm{III}_{k,h}$ of
Table~\ref{tab:rank1}, where $k\ge1$, $j,h\in\{0,1\}$, and $j=0$ for odd $k$.
\end{mainthm}

\begin{table}[htbp]
\centering\tabsetup
\begin{tabular}{@{}llccc@{}}
\toprule
Brace & $k(A)$ & $m(A)$ & $\Gam_{A}$ & $A^{\circ}$\\
\midrule
$\mathrm{I}_{k}$ & $k\ge1$ & $1$ & $\Z$ & $\wg{p1}$\\
$\mathrm{II}_{k,0}$ & $k\ge1$ odd & $1$ & $\Dinf$ & $\wg{cm}$\\
$\mathrm{II}_{k,0}$ & $k\ge2$ even & $1$ & $\Dinf$ & $\wg{pm}$\\
$\mathrm{II}_{k,1}$ & $k\ge2$ even & $1$ & $\Dinf$ & $\wg{pg}$\\
$\mathrm{III}_{k,0}$ & $k\ge1$ & $2$ & $\Dinf$ & $\wg{pg}$\\
$\mathrm{III}_{k,1}$ & $k\ge1$ & $2$ & $\Dinf$ & $\wg{cm}$\\
\bottomrule
\end{tabular}
\caption{The invariants of the braces of Table~\ref{tab:rank1}.}
\label{tab:rank1inv}
\end{table}

\begin{mainthm}[Isomorphism criterion for socle of rank one]\label{thm:C}
Let $A$ be a brace on $\Z^{2}$ with $\rk\Soc(A)=1$. Then $\Gam_{A}$ is isomorphic to $\Z$ or
to the infinite dihedral group $\Dinf$, and $\Soc(A)\subseteq\Fix(A)$. Let
\[
m(A)=\ind{\Fix(A)}{\Soc(A)},\qquad
k(A)=\begin{cases}\ind{\Soc(A)}{A^{2}} & \text{if }\Gam_{A}\cong\Z,\\[2pt]
\tfrac12\ind{\Z^{2}}{A^{2}} & \text{if }\Gam_{A}\cong\Dinf.\end{cases}
\]
For the braces of Table~\ref{tab:rank1}, the invariants $m(A)$, $\Gam_{A}$, $k(A)$ and
$A^{\circ}$ take the values listed in Table~\ref{tab:rank1inv}. Moreover, two braces on
$\Z^{2}$ with socle of rank one are isomorphic if and only if they have the same $m(A)$,
isomorphic groups $\Gam_{A}$, the same $k(A)$ and isomorphic multiplicative groups.
\end{mainthm}

\begin{maincor}[Multiplicative groups]\label{cor:D}
\leavevmode
\begin{enumerate}[label=\textup{(\alph*)},leftmargin=*]
\item Let $A$ be a brace on $\Z^{2}$ with socle of rank two. Then $A^{\circ}$ is isomorphic to
one of $\wg{p1}$, $\wg{p2}$, $\wg{pm}$, $\wg{pg}$, $\wg{cm}$, $\wg{pmm}$, $\wg{pmg}$, $\wg{pgg}$,
$\wg{cmm}$, $\wg{p3}$, $\wg{p4}$, $\wg{p4g}$, and each of these groups occurs \textup{(}this is
\cite[Theorem~3]{Rump-cofinite}\textup{)}. More precisely, the multiplicative groups of
$\C{1},\dots,\C{16}$ are as in Table~\ref{tab:rank2}, so $\wg{pg}$ and $\wg{pmg}$ occur twice,
$\wg{pgg}$ three times, and each other group once.
\item Let $A$ be a brace on $\Z^{2}$ with socle of rank one. Then $A^{\circ}$ is isomorphic to
$\wg{p1}$, $\wg{pm}$, $\wg{pg}$ or $\wg{cm}$. More precisely, the multiplicative groups of the
braces of Table~\ref{tab:rank1} are as given there.
\end{enumerate}
\end{maincor}

\begin{maincor}[\mbox{$\lambda$-homomorphic} braces]\label{cor:E}
Let $A$ be a brace on $\Z^{2}$. Then $A$ is \mbox{$\lambda$-homomorphic} if and only if $A$ is
isomorphic to one of $\C{1},\dots,\C{11}$ or to $\mathrm{I}_{k}$ for some $k\ge1$. Moreover,
$A$ is \mbox{$\lambda$-homomorphic} with cyclic linear image, that is, \mbox{$\lambda$-cyclic} in the sense of
paper \cite{BNY22}, if and only if $A$ is isomorphic to one of $\C{1},\dots,\C{7}$ or to
$\mathrm{I}_{k}$ for some $k\ge1$.
\end{maincor}

Corollary~\ref{cor:D}(a) recovers the theorem of Rump \cite[Theorem~3]{Rump-cofinite} on the
wallpaper groups that occur, with a different proof of the exclusion of $\wg{p6}$, $\wg{p3m1}$,
$\wg{p31m}$, $\wg{p6m}$ and $\wg{p4m}$. The classification of braces is finer, since $\wg{pg}$,
$\wg{pmg}$ and $\wg{pgg}$ are multiplicative groups of several non-isomorphic braces. The
examples in paper \cite{Rump-cofinite} realise fourteen of the sixteen braces, all except
$\C{9}$ and $\C{15}$. Theorems~\ref{thm:B} and~\ref{thm:C} agree with the classification of
Rump \cite{Rump-noncofinite}, obtained independently: the braces $\mathrm{I}_{k}$,
$\mathrm{II}_{k,j}$ and $\mathrm{III}_{k,h}$ correspond to his sequences $B_{a}$, $A_{a,e}$ and
$C_{a}$, $D_{a}$, $E_{a}$, respectively. By Corollary~\ref{cor:E}, the infinitely many pairs from paper
\cite{NN25} give only $\C{1},\dots,\C{11}$ and $\mathrm{I}_{k}$.

Section~\ref{sec:prelim} collects auxiliary results, Sections~\ref{sec:rank2}
and~\ref{sec:rank1} classify the braces with socle of rank two and one, and
Section~\ref{sec:lamhom} treats the \mbox{$\lambda$-homomorphic} braces.

~\\
\noindent\textbf{Acknowledgements.} The first and second authors were supported by the National
Natural Science Foundation of China (Grant No.~12371021). Some of the results concerning the
isomorphism classes of \mbox{$\lambda$-homomorphic} braces on $\Z^{2}$ and their multiplicative
groups were obtained during the Great Mathematical Workshop 2025
(\url{https://bmm.mca.nsu.ru/project/117}). These results were obtained as part of a student
project on skew braces given by the second author. The project was carried out by
E.~Zhulanov, A.~Ilyasov, E.~Marus, A.~Silantyev, K.~Starodubets, A.~Uglev and I.~Cheremnov
under the supervision of the third author. We thank all the project participants for their
work.

\section{Preliminaries}\label{sec:prelim}

\subsection{Linear groups and wallpaper groups}\label{subsec:linear}

We identify $\Aut(\Z^{2},+)$ with $\GL_{2}(\Z)$. Matrices are denoted by capital letters,
except for $\varphi,\psi$, which are kept from paper \cite{NN25}, and the matrices $\lam_{a}$.
Two matrices $M,N\in\GL_{2}(\Z)$ are \emph{conjugate}, written $M\sim N$, if $N=TMT^{-1}$ for
some $T\in\GL_{2}(\Z)$, and subgroups of $\GL_{2}(\Z)$ are called conjugate if they are related
in the same way. The \emph{normaliser} of a subgroup $\Gam\le\GL_{2}(\Z)$ is
$\Nn(\Gam)=\{T\in\GL_{2}(\Z):T\Gam T^{-1}=\Gam\}$. A matrix of order $2$ and determinant $-1$
is called a \emph{reflection}. For example, $R$, $-R$, $W$ and $-W$ are reflections. The matrix
$J$ has order $4$, and $\Om$ has order $3$. From $RUR=U^{-1}$ we get
\begin{equation}\label{eq:RU}
  RU^{i}R=U^{-i},\qquad U^{i}R=RU^{-i},\qquad (RU^{i})^{2}=I\qquad\text{for all }i\in\Z ,
\end{equation}
and we use the identities $\tri{n+n'}=\tri{n}+\tri{n'}+nn'$ and $\tri{-n}=\tri{n}+n$ for all
$n,n'\in\Z$.

A vector $g\in\Z^{2}$ is called \emph{primitive} if $\gcd(g_{1},g_{2})=1$, or equivalently, if
$g$ is the first column of a matrix in $\GL_{2}(\Z)$. The subgroup $\Lt{n}{c_{1},c_{2}}$ is the
kernel of the surjection $\Z^{2}\to\Z/n$, $a\mapsto c_{1}a_{1}+c_{2}a_{2}\pmod n$, so the
quotient $\Z^{2}/\Lt{n}{c_{1},c_{2}}$ is cyclic of order $n$. For example,
$\Lt{2}{0,1}=\Z e_{1}\oplus2\Z e_{2}$. We also write $\Lt{n}{c}=\Lt{n}{c_{1},c_{2}}$ for the
vector $c=(c_{1},c_{2})$. Since
$c_{1}a_{1}+c_{2}a_{2}=c^{\top}a=\bigl((M^{-1})^{\top}c\bigr)^{\top}Ma$, we have
\begin{equation}\label{eq:Lc}
  M\Lt{n}{c}=\Lt{n}{(M^{-1})^{\top}c}\qquad\text{for all }M\in\GL_{2}(\Z),
\end{equation}
and $\Lt{n}{c}=\Lt{n}{c'}$ if and only if $c'\equiv uc\pmod n$ for a unit $u$ modulo $n$. Let
$M$ be a reflection and let $L\le\Z^{2}$ satisfy $ML=L$. Then the subgroups $L\cap\ker(M-I)$
and $L\cap\ker(M+I)$ are called the \emph{eigenlattices} of $M$ in $L$.

\begin{lemma}\label{lem:reflections}
Let $M$ be a reflection. Then $M$ is conjugate to exactly one of $R$ and $W$. Moreover, $M$ is
conjugate to $R$ if and only if the group $\Z^{2}/(M-I)\Z^{2}$ has an element of order $2$. In
particular, if $M\equiv I\pmod2$, then $M$ is conjugate to $R$.
\end{lemma}

\begin{proof}
The eigenvalues of $M$ are $1$ and $-1$, so $\Z^{2}\cap\ker(M-I)=\Z g$ for a primitive vector
$g$. If $T\in\GL_{2}(\Z)$ has the first column $g$, then $T^{-1}MT$ fixes $e_{1}$ and has
determinant $-1$, so $T^{-1}MT=RU^{n}$ for some $n\in\Z$. By \eqref{eq:RU},
$U^{i}RU^{n}U^{-i}=RU^{n-2i}$, so $M$ is conjugate to $R$ or to $RU$. If $N=SMS^{-1}$ with
$S\in\GL_{2}(\Z)$, then $(N-I)\Z^{2}=S(M-I)\Z^{2}$, so
$\Z^{2}/(M-I)\Z^{2}\cong\Z^{2}/(N-I)\Z^{2}$. As $(R-I)\Z^{2}=2\Z e_{2}$,
$(RU-I)\Z^{2}=\Z(1,-2)$ and $(W-I)\Z^{2}=\Z(1,-1)$, this quotient is $\Z\oplus\Z/2$ for $R$ and
$\Z$ for $RU$ and $W$. Hence $R\not\sim RU$ and $W\sim RU$. If $M\equiv I\pmod2$, then
$\Z^{2}/(M-I)\Z^{2}$ maps onto the non-cyclic group $\Z^{2}/2\Z^{2}$, so it is not $\Z$, and
$M\sim R$.
\end{proof}

\paragraph{Finite subgroups of $\GL_{2}(\Z)$.}
Up to conjugacy, these are the thirteen groups \cite{BBNWZ}
\begin{gather*}
  \{I\},\quad \{\pm I\},\quad \langle R\rangle,\quad \langle W\rangle,\quad
  C_{3},\quad C_{4},\quad C_{6}=\langle-\Om\rangle,\quad \Vd,\quad \Va,\\
  D_{3}^{+}=\langle\Om,W\rangle,\quad D_{3}^{-}=\langle\Om,-W\rangle,\quad D_{4},\quad
  D_{6}=\langle-\Om,W\rangle .
\end{gather*}
The superscripts in $\Vd=\{\pm I,\pm R\}$ and $\Va=\{\pm I,\pm W\}$ stand for `diagonal' and
`antidiagonal'.

\paragraph{Wallpaper groups.}
A discrete group of isometries of the Euclidean plane that contains two linearly independent
translations is called a \emph{wallpaper group}. Its translations form a lattice, called the
\emph{translation lattice}, and the linear parts of its elements form a finite group, called
the \emph{point group}. Up to conjugation by affine maps there are seventeen wallpaper groups
\cite{Fedorov}, and by Bieberbach's second theorem \cite{Bieberbach2} two wallpaper groups are
isomorphic if and only if they are conjugate by an affine map. We write the elements of a
wallpaper group $\mathcal W$ as maps $v\mapsto Mv+w$ of $\R^{2}$. Let $M$ be a reflection. Then
the square of $v\mapsto Mv+w$ is the translation by $(I+M)w$. The element is called a
\emph{mirror} if $(I+M)w=0$, and then it fixes a line pointwise, called its \emph{axis}.
Otherwise it is called a \emph{glide}. A reflection $M$ in the point group is said to be
\emph{realised by a mirror} if $\mathcal W$ contains a mirror with linear part $M$. The fixed
point of an element of $\mathcal W$ with linear part $-I$ is called a \emph{\mbox{$2$-fold} rotation
centre}.

\begin{proposition}\label{prop:recognition}
Let $\mathcal W$ be a wallpaper group with point group $\Gam$ and translation lattice $L$.
Then the following hold.
\begin{enumerate}[label=\textup{(\alph*)},leftmargin=*]
\item If $\Gam$ is $\{I\}$, $\{\pm I\}$, or cyclic of order $3$ or $4$, then $\mathcal W$ is
$\wg{p1}$, $\wg{p2}$, $\wg{p3}$ or $\wg{p4}$, respectively.
\item Let $\Gam=\{I,M\}$ with $M$ a reflection. If $M$ is not realised by a mirror, then
$\mathcal W$ is $\wg{pg}$. If $M$ is realised by a mirror, then $\mathcal W$ is $\wg{pm}$ if $L$
is the sum of the eigenlattices of $M$, and $\wg{cm}$ otherwise.
\item Let $\Gam=\{\pm I,\pm M\}$ with $M$ a reflection. If neither $M$ nor $-M$ is realised by
a mirror, then $\mathcal W$ is $\wg{pgg}$, and if exactly one of them is, then $\mathcal W$ is
$\wg{pmg}$. If both are realised by mirrors, then $\mathcal W$ is $\wg{pmm}$ if every \mbox{$2$-fold}
rotation centre lies on a mirror axis, and $\wg{cmm}$ otherwise.
\item Let $\Gam$ be dihedral of order $8$. If every reflection in $\Gam$ is realised by a
mirror, then $\mathcal W$ is $\wg{p4m}$, and otherwise it is $\wg{p4g}$.
\end{enumerate}
\end{proposition}

The criteria of Proposition~\ref{prop:recognition} are standard, see
\cite{CBGS,Schattschneider} and \cite[Section~4.5]{CoxeterMoser}.

\subsection{Skew braces}\label{subsec:skew}

\begin{definition}\label{def:brace}
A triple $(A,+,\circ)$ such that $(A,+)$ and $(A,\circ)$ are groups and
\begin{equation}\label{eq:bracelaw}
  a\circ(b+c)=(a\circ b)-a+(a\circ c)\qquad\text{for all }a,b,c\in A
\end{equation}
is called a \emph{skew \textup{(}left\textup{)} brace}, and a \emph{\textup{(}left\textup{)}
brace} if $(A,+)$ is abelian. The groups $(A,+)$ and $A^{\circ}=(A,\circ)$ are called the
\emph{additive group} and the \emph{multiplicative group} of $A$. A brace with additive group $\Z^{2}$
is called a \emph{brace on $\Z^{2}$}, and a bijection between skew braces that respects both
operations is called an \emph{isomorphism}.
\end{definition}

We use the following standard facts \cite{CJO,Rump-radical}. The groups $(A,+)$ and
$(A,\circ)$ have the same neutral element $0$. For $a\in A$ the map
$\lam_{a}(b)=-a+(a\circ b)$ is an automorphism of $(A,+)$, and
\begin{equation}\label{eq:hom}
  \lam_{a\circ b}=\lam_{a}\lam_{b}\quad\text{and}\quad a\circ b=a+\lam_{a}(b)\qquad
  \text{for all }a,b\in A .
\end{equation}
For a brace $A$ the \emph{socle} is the kernel $\Soc(A)=\{a\in A:\lam_{a}=\mathrm{id}\}$ of the
homomorphism $\lam\colon A^{\circ}\to\Aut(A,+)$. Thus a brace on $\Z^{2}$ is determined by the
map $\lam\colon\Z^{2}\to\GL_{2}(\Z)$, and a map $\lam$ defines a brace on $\Z^{2}$ if and only if
$a\circ b=a+\lam_{a}b$ is a group operation, as \eqref{eq:bracelaw} then holds.

\begin{lemma}[{[\citen{GV}, Proposition~4.3]}]\label{lem:iso}
Let $A$ and $A'$ be braces on $\Z^{2}$ with maps $\lam$ and $\lam'$. Then the isomorphisms
$A\to A'$ are the maps $a\mapsto Ta$ with $T\in\GL_{2}(\Z)$ such that
\begin{equation}\label{eq:iso}
  \lam'_{Ta}=T\lam_{a}T^{-1}\qquad\text{for all }a\in\Z^{2}.
\end{equation}
\end{lemma}

For a subgroup $\Gam\le\GL_{2}(\Z)$ we put $I_{\Gam}\Z^{2}=\sum_{M\in\Gam}(M-I)\Z^{2}$, so that
$A^{2}=I_{\Gam_{A}}\Z^{2}$ for every brace $A$ on $\Z^{2}$. The fixator and $A^{2}$ are as in
papers \cite{Rump-radical} and \cite[Section~2]{Rump-cofinite}. By Lemma~\ref{lem:iso}, an
isomorphism $a\mapsto Ta$ induces an isomorphism of the multiplicative groups, conjugates
$\Gam_{A}$ by $T$, and maps $\Soc(A)$, $\Fix(A)$ and $A^{2}$ onto the corresponding subgroups,
so the conjugacy class of $\Gam_{A}$ and the indices and quotients formed from these subgroups
are isomorphism invariants.

\subsection{The socle correspondence}\label{subsec:triples}

\begin{definition}\label{def:cocycle}
Let $\Gam\le\GL_{2}(\Z)$ act on an abelian group $\Qq$. A map $\sigma\colon\Gam\to\Qq$ is a
\emph{cocycle} if
\begin{equation}\label{eq:cocycle}
  \sigma(MN)=\sigma(M)+M\sigma(N)\qquad\text{for all }M,N\in\Gam ,
\end{equation}
and a \emph{bijective cocycle} if moreover it is a bijection.
\end{definition}

Every cocycle satisfies $\sigma(I)=0$ and $\sigma(M^{-1})=-M^{-1}\sigma(M)$. For a brace $A$ on
$\Z^{2}$ we put $\Gam=\Gam_{A}$, $L=\Soc(A)$, $\Qq=\Z^{2}/L$ and $[a]=a+L$.

\begin{lemma}[Socle correspondence]\label{lem:socle}
\leavevmode
\begin{enumerate}[label=\textup{(\alph*)},leftmargin=*]
\item Let $A$ be a brace on $\Z^{2}$. Then $ML=L$ for all $M\in\Gam$, the map $\lam$ induces a
bijection $\bar\lam\colon\Qq\to\Gam$, $[a]\mapsto\lam_{a}$, and
$\sigma=\bar\lam^{-1}\colon\Gam\to\Qq$ is a bijective cocycle. In particular,
$|\Gam|=|\Z^{2}/L|$, so $\Soc(A)$ has rank two if and only if $\Gam$ is finite, and then
$\ind{\Z^{2}}{\Soc(A)}=|\Gam_{A}|$.
\item Let $\Gam\le\GL_{2}(\Z)$, let $L\le\Z^{2}$ be \mbox{$\Gam$-invariant}, and let
$\sigma\colon\Gam\to\Z^{2}/L$ be a bijective cocycle. Then $\lam_{a}=\sigma^{-1}([a])$
defines a brace $A$ on $\Z^{2}$ with $\Gam_{A}=\Gam$ and $\Soc(A)=L$.
\item The constructions in \textup{(a)} and \textup{(b)} are inverse to each other, and two
triples $(\Gam,L,\sigma)$ define isomorphic braces if and only if they are related by some
$T\in\GL_{2}(\Z)$ acting by
\[
(\Gam,L,\sigma)\mapsto(T\Gam T^{-1},\ TL,\ \sigma^{T}),\qquad
\sigma^{T}(TMT^{-1})=T\sigma(M).
\]
\end{enumerate}
\end{lemma}

\begin{proof}
(a) Let $s\in L$ and $a\in\Z^{2}$, and let $a^{-1}=-\lam_{a}^{-1}(a)$ be the inverse of $a$ in
$A^{\circ}$. By \eqref{eq:hom} and $\lam_{s}=I$,
$a\circ s\circ a^{-1}=a+\lam_{a}s+\lam_{a}(a^{-1})=\lam_{a}s$. As $L=\ker\lam$ is normal in
$A^{\circ}$, we get $\lam_{a}L\subseteq L$, and equality holds because the same applies to
$\lam_{a}^{-1}=\lam_{a^{-1}}$. The fibres of $\lam$ are the cosets
$a\circ L=\{a+\lam_{a}s:s\in L\}=a+L$, so $\bar\lam$ is a well-defined bijection onto $\Gam$.
Finally, by \eqref{eq:hom},
$\sigma(\lam_{a}\lam_{b})=\sigma(\lam_{a\circ b})=[a+\lam_{a}b]=\sigma(\lam_{a})+\lam_{a}\sigma(\lam_{b})$.

(b) As $\sigma(I)=0$, we have $\lam_{0}=I$, so $0$ is a two-sided neutral element. For
$a,b\in\Z^{2}$, by \eqref{eq:cocycle},
$\sigma(\lam_{a}\lam_{b})=[a]+\lam_{a}[b]=[a\circ b]=\sigma(\lam_{a\circ b})$, and hence
$\lam_{a}\lam_{b}=\lam_{a\circ b}$, as $\sigma$ is injective. This gives associativity,
$(a\circ b)\circ c=a+\lam_{a}b+\lam_{a}\lam_{b}c=a\circ(b\circ c)$, and
$a\circ\bigl(-\lam_{a}^{-1}(a)\bigr)=0$, so every element has a right inverse and $\circ$ is a
group operation. As $\sigma$ is surjective, $\Gam_{A}=\Gam$, and $\lam_{a}=I$ if and only if
$[a]=\sigma(I)=0$, so $\Soc(A)=L$.

(c) The first statement follows from the constructions. Let $A$ and $A'$ have the triples
$(\Gam,L,\sigma)$ and $(\Gam',L',\sigma')$. If \eqref{eq:iso} holds for $T$, then
$\Gam'=T\Gam T^{-1}$, $L'=TL$ and $\sigma'(T\lam_{a}T^{-1})=[Ta]=T\sigma(\lam_{a})$.
Conversely, if the triples are related by $T$, then
$\sigma'(T\lam_{a}T^{-1})=T\sigma(\lam_{a})=[Ta]=\sigma'(\lam'_{Ta})$, which gives
\eqref{eq:iso}. Now apply Lemma~\ref{lem:iso}.
\end{proof}

The triple $(\Gam,L,\sigma)$ is called the \emph{triple} of the brace. Lemma~\ref{lem:socle}
collects facts known from \cite[Proposition~1.11]{GV}, \cite[Corollaries~2.11 and~3.3]{LSZ26},
\cite[Propositions~1 and~3]{Rump-cofinite}, and part (c) is the analogue, for a fixed linear
image, of \cite[Theorem~4.4]{LSZ26}.

Let $(\Gam,L,\sigma)$ be the triple of a brace, and let $T\in\Nn(\Gam)$ satisfy $TL=L$. Then $T$
acts on $\Qq$ by $[a]\mapsto[Ta]$, and by Lemma~\ref{lem:socle}(c) the triple
$(\Gam,L,\sigma^{T})$ with
\begin{equation}\label{eq:sigmaT}
  \sigma^{T}(M)=T\sigma(T^{-1}MT)\qquad\text{for all }M\in\Gam
\end{equation}
defines an isomorphic brace. Moreover, two bijective cocycles for the same pair $(\Gam,L)$
define isomorphic braces if and only if they lie in one orbit of the group
$\{T\in\Nn(\Gam):TL=L\}$. If $\Gam$ is abelian and $T\in\Gam$, then $\sigma^{T}=T\sigma$. As $-I$
is central, $T=-I$ is always allowed, and it gives $\sigma^{-I}=-\sigma$. In terms of $\pi=\sigma^{-1}$, which gives the brace by
$\lam_{a}=\pi([a])$, formula \eqref{eq:sigmaT} reads
\begin{equation}\label{eq:piT}
  \pi^{T}(x)=T\pi(T^{-1}x)T^{-1}\qquad\text{for all }x\in\Qq .
\end{equation}
Finally, let $\mathcal S$ be a set of generators of $\Gam$. Since $MN-I=(M-I)N+(N-I)$,
$M^{-1}-I=-(M-I)M^{-1}$ and $(M-I)N\Z^{2}=(M-I)\Z^{2}$, the matrices $M\in\Gam$ with
$(M-I)\Z^{2}\subseteq\sum_{X\in\mathcal S}(X-I)\Z^{2}$ form a subgroup containing $\mathcal S$.
Hence
\begin{equation}\label{eq:gens}
  I_{\Gam}\Z^{2}=\sum_{X\in\mathcal S}(X-I)\Z^{2},
\end{equation}
and the vectors fixed by $\Gam$ are the common fixed vectors of the elements of $\mathcal S$.

We find cocycles from a presentation. For a matrix $X$ and an integer $n\ge0$ let
\[
  S_{n}(X)=I+X+\dots+X^{n-1},\qquad\text{so that }S_{0}(X)=0 .
\]

\begin{lemma}[{Cocycles from a presentation, \cite[Chapter~IV, Section~2]{Brown}}]\label{lem:presentation}
Let $\Gam=\langle\mathcal S\mid\mathcal R\rangle$ be a presentation, and let $\Gam$ act on an
abelian group $\Qq$. Then every map $\mathcal S\to\Qq$ extends in at most one way to a cocycle
on $\Gam$, and it extends if and only if every relator in $\mathcal R$ evaluates to $0$, where a
word is evaluated by the rules $\sigma(XY)=\sigma(X)+X\sigma(Y)$ and
$\sigma(X^{-1})=-X^{-1}\sigma(X)$. Moreover, every cocycle satisfies
$\sigma(X^{n})=S_{n}(X)\sigma(X)$ for $n\ge0$.
\end{lemma}

\begin{lemma}[Conjugation by elements of $\Gam$]\label{lem:inner}
Let $L\le\Z^{2}$ be invariant under $\Gam\le\GL_{2}(\Z)$, let $\sigma\colon\Gam\to\Qq=\Z^{2}/L$
be a cocycle, and put $\delta_{x}(M)=(M-I)x$ for $x\in\Qq$. Then the following hold.
\begin{enumerate}[label=\textup{(\alph*)},leftmargin=*]
\item Each $\sigma+\delta_{x}$ is a cocycle, and $\delta_{x}=\delta_{x'}$ if and only if
$x-x'$ is fixed by $\Gam$.
\item If $\sigma$ is bijective, then $\sigma+\delta_{x}$ is bijective for every $x\in\Qq$, and
the triples $(\Gam,L,\sigma)$ and $(\Gam,L,\sigma+\delta_{x})$ define isomorphic braces.
\item If $\sigma$ is not bijective, then no $\sigma+\delta_{x}$ is bijective.
\end{enumerate}
\end{lemma}

\begin{proof}
Part (a) follows from $(MN-I)x=(M-I)x+M(N-I)x$. For (b), choose $X\in\Gam$ with $\sigma(X)=x$.
By \eqref{eq:cocycle} for $MX=X\cdot X^{-1}MX$ and by \eqref{eq:sigmaT},
\[
\sigma^{X}(M)=X\sigma(X^{-1}MX)=\sigma(MX)-\sigma(X)=\sigma(M)+(M-I)x,
\]
so $\sigma+\delta_{x}=\sigma^{X}$, which gives (b). Part (c) follows from (b), since
$\sigma=(\sigma+\delta_{x})+\delta_{-x}$.
\end{proof}

Lemma~\ref{lem:inner}(b) is \cite[Proposition~2]{Rump-cofinite} in our language. The next
result uses the embedding $a\mapsto(\lam_{a},a)$ into the holomorph \cite[Theorem~4.2]{GV},
\cite[Lemma~3.1]{LSZ26}.

\begin{proposition}[Affine model]\label{prop:affine}
Let $A$ be a brace on $\Z^{2}$, and let $f_{a}(v)=a+\lam_{a}v$ for $a\in\Z^{2}$ and $v\in\R^{2}$.
Then $a\mapsto f_{a}$ is an isomorphism of $A^{\circ}$ onto a group of affine maps of $\R^{2}$,
and $f_{a}$ is a translation if and only if $a\in\Soc(A)$. If $\Soc(A)$ has rank two, then for a
suitable inner product on $\R^{2}$ this group is a wallpaper group with translation lattice
$\Soc(A)$ and point group $\Gam_{A}$.
\end{proposition}

\begin{proof}
By \eqref{eq:hom}, $f_{a}f_{b}(v)=a+\lam_{a}b+\lam_{a}\lam_{b}v=f_{a\circ b}(v)$, and
$f_{a}(0)=a$, so $a\mapsto f_{a}$ is an injective homomorphism. The map $f_{a}$ is affine with
linear part $\lam_{a}$, so it is a translation if and only if $a\in\Soc(A)$. Let $\Soc(A)$ have
rank two. Then $\Gam_{A}$ is finite by Lemma~\ref{lem:socle}(a).

The elements of a wallpaper group are isometries, but the maps $f_{a}$ need not preserve the
usual distance on $\R^{2}$. For instance, $\Om\in C_{3}$ maps $e_{2}$ of length $1$ to
$(-1,-1)$ of length $\sqrt2$. We therefore measure lengths in a different way, adapted to
$\Gam_{A}$. Let $\langle u,v\rangle=u_{1}v_{1}+u_{2}v_{2}$ be the usual inner product, and put
\[
  \langle u,v\rangle_{A}=\sum_{M\in\Gam_{A}}\langle Mu,Mv\rangle\qquad\text{for }u,v\in\R^{2},
\]
a sum of $|\Gam_{A}|$ terms. Each term is bilinear and symmetric in $u,v$, and so is the sum.
For $u\neq0$ the term with $M=I$ is $\langle u,u\rangle>0$ and the other terms are $\ge0$, so
$\langle u,u\rangle_{A}>0$. Thus $\langle\,\cdot\,,\cdot\,\rangle_{A}$ is an inner product on
$\R^{2}$. Now let $N\in\Gam_{A}$. When $M$ runs over $\Gam_{A}$, the product $MN$ also runs over
$\Gam_{A}$, taking each value once. Therefore
\[
  \langle Nu,Nv\rangle_{A}=\sum_{M\in\Gam_{A}}\langle MNu,MNv\rangle
  =\sum_{M'\in\Gam_{A}}\langle M'u,M'v\rangle=\langle u,v\rangle_{A},
\]
that is, every $N\in\Gam_{A}$ preserves $\langle\,\cdot\,,\cdot\,\rangle_{A}$. Let
$\lVert w\rVert_{A}=\langle w,w\rangle_{A}^{1/2}$. Since $f_{a}(u)-f_{a}(v)=\lam_{a}(u-v)$ and
$\lam_{a}\in\Gam_{A}$, we get $\lVert f_{a}(u)-f_{a}(v)\rVert_{A}=\lVert u-v\rVert_{A}$. So every
$f_{a}$ is an isometry of the Euclidean plane $(\R^{2},\langle\,\cdot\,,\cdot\,\rangle_{A})$.
Finally, the translations $f_{s}$ with $s\in\Soc(A)$ form a lattice of rank two and a subgroup of
finite index, so the group is discrete.
\end{proof}

The fact that $A^{\circ}$ is crystallographic if $\Soc(A)$ has rank two is also proved in
\cite[Proposition~4]{Rump-cofinite}. In the affine model, let $\lam_{a}=M$ be a reflection.
Then $f_{a}^{2}=f_{a\circ a}$ is the translation by $a\circ a=(I+M)a$. So $f_{a}$ is a mirror if
$(I+M)a=0$, with the axis $\{v:(I-M)v=a\}$, and a glide otherwise. Hence $M$ is realised by a
mirror if and only if $(I+M)a=0$ for some $a$ with $\lam_{a}=M$. If $\lam_{a}=-I$, then
$f_{a}(v)=a-v$ is a half-turn about the \mbox{$2$-fold} rotation centre $a/2$.

\subsection{\texorpdfstring{\mbox{$\lambda$-homomorphic} braces}{Lambda-homomorphic braces}}\label{subsec:lamhom}

A brace is called \emph{\mbox{$\lambda$-homomorphic}} if $\lam_{a+b}=\lam_{a}\lam_{b}$ for all $a,b$
\cite{BNY22}. A \mbox{$\lambda$-homomorphic} brace on $\Z^{2}$ is the brace with multiplication given by \eqref{eq:NNlaw} with
$\varphi=\lam_{e_{1}}$ and $\psi=\lam_{e_{2}}$, since
$\lam_{a}=\lam_{e_{1}}^{a_{1}}\lam_{e_{2}}^{a_{2}}$ for $a=a_{1}e_{1}+a_{2}e_{2}$.

\begin{proposition}\label{prop:lamhom}
Let $A$ be a brace on $\Z^{2}$ with triple $(\Gam,L,\sigma)$. Then the following are
equivalent:
\begin{enumerate}[label=\textup{(\roman*)},leftmargin=*]
\item $A$ is \mbox{$\lambda$-homomorphic};
\item $\Gam$ acts trivially on $\Qq$, that is, $I_{\Gam}\Z^{2}\subseteq L$;
\item $\sigma$ is a group isomorphism $\Gam\to\Qq$.
\end{enumerate}
\end{proposition}

The equivalence of (i) and (ii) is \cite[Theorem~2.3]{BNY22}, see also \cite[Lemma~3]{NN25}.

\begin{proof}
The two formulations in (ii) agree, since $\Gam$ acts trivially on $\Qq$ if and only if
$(M-I)b\in L$ for all $M\in\Gam$ and $b\in\Z^{2}$. If (ii) holds, then \eqref{eq:cocycle} says
that $\sigma$ is a homomorphism, which gives (iii). If (iii) holds, then
$\lam_{a}=\sigma^{-1}([a])$ is the composite of two homomorphisms, which gives (i). If (i)
holds, then for $a,b\in\Z^{2}$, by \eqref{eq:hom},
$\lam_{a}\lam_{b}=\lam_{a\circ b}=\lam_{a+\lam_{a}b}=\lam_{a}\lam_{\lam_{a}b}$, so
$\lam_{\lam_{a}b-b}=\lam_{\lam_{a}b}\lam_{b}^{-1}=I$, that is, $(\lam_{a}-I)b\in L$, which is
(ii).
\end{proof}

We state in our notation the main result of paper \cite{NN25}, namely Theorem~A there together
with Lemmas~3 and~6. In the congruences of Table~\ref{tab:NN}, an entry $*$ imposes no condition.

\begin{theorem}[Nasybullov--Novikov \cite{NN25}]\label{thm:NN}
Let $\varphi,\psi\in\GL_{2}(\Z)$. Then the operation \eqref{eq:NNlaw} defines a
\mbox{$\lambda$-homomorphic} brace on $\Z^{2}$ if and only if $\varphi$ and $\psi$ satisfy one of the
conditions \mbox{\textup{(1.1)--(4.2)}} of Table~\ref{tab:NN}. In case~\textup{(1.2)},
$B=\begin{psmallmatrix*}[r]1+pq&q^{2}\\-p^{2}&1-pq\end{psmallmatrix*}$ and $d,p,q\in\Z$ with
$\gcd(p,q)=1$.
\end{theorem}

\begin{table}[htbp]
\centering\small\renewcommand{\arraystretch}{1.3}
\begin{tabular}{@{}llll@{}}
\toprule
Case & $\varphi$, $\psi$ & Trace & Congruence\\
\midrule
\multicolumn{4}{@{}l}{\textbf{(1)}\quad$\det\varphi=\det\psi=1$}\\
(1.1) & $\varphi,\psi\in\{I,-I\}$ & --- & ---\\
(1.2) & $\varphi=B^{dp}$, $\psi=B^{dq}$ & --- & ---\\
(1.3) & $\varphi=I$ & $\tr\psi=-1$ &
  $\psi\equiv\begin{psmallmatrix*}[r]1&1\\0&1\end{psmallmatrix*}$ or $\begin{psmallmatrix*}[r]1&2\\0&1\end{psmallmatrix*}\pmod3$\\
(1.4) & $\psi=I$ & $\tr\varphi=-1$ &
  $\varphi\equiv\begin{psmallmatrix*}[r]1&0\\1&1\end{psmallmatrix*}$ or $\begin{psmallmatrix*}[r]1&0\\2&1\end{psmallmatrix*}\pmod3$\\
(1.5) & $\psi=\varphi$ & $\tr\varphi=-1$ &
  $\varphi\equiv\begin{psmallmatrix*}[r]0&2\\1&2\end{psmallmatrix*}$ or
  $\begin{psmallmatrix*}[r]2&1\\2&0\end{psmallmatrix*}\pmod3$\\
(1.6) & $\psi=\varphi^{-1}$ & $\tr\varphi=-1$ &
  $\varphi\equiv\begin{psmallmatrix*}[r]0&1\\2&2\end{psmallmatrix*}$ or
  $\begin{psmallmatrix*}[r]2&2\\1&0\end{psmallmatrix*}\pmod3$\\
\midrule
\multicolumn{4}{@{}l}{\textbf{(2)}\quad$\det\varphi=1$,\ \ $\det\psi=-1$}\\
(2.1) & $\varphi=I$ & $\tr\psi=0$ &
  $\psi\equiv\begin{psmallmatrix*}[r]1&*\\0&1\end{psmallmatrix*}\pmod2$\\
(2.2) & $\varphi=-I$ & $\tr\psi=0$ & $\psi\equiv I\pmod2$\\
\midrule
\multicolumn{4}{@{}l}{\textbf{(3)}\quad$\det\varphi=-1$,\ \ $\det\psi=1$}\\
(3.1) & $\psi=I$ & $\tr\varphi=0$ &
  $\varphi\equiv\begin{psmallmatrix*}[r]1&0\\ *&1\end{psmallmatrix*}\pmod2$\\
(3.2) & $\psi=-I$ & $\tr\varphi=0$ & $\varphi\equiv I\pmod2$\\
\midrule
\multicolumn{4}{@{}l}{\textbf{(4)}\quad$\det\varphi=\det\psi=-1$}\\
(4.1) & $\psi=\varphi$ & $\tr\varphi=0$ & $\varphi\equiv I$ or $W\pmod2$\\
(4.2) & $\psi=-\varphi$ & $\tr\varphi=0$ & $\varphi\equiv I\pmod2$\\
\bottomrule
\end{tabular}
\caption{The conditions of Theorem~\ref{thm:NN}. In case~(1.2), $B$, $d$, $p$, $q$ are as in
Theorem~\ref{thm:NN}.}
\label{tab:NN}
\end{table}

\begin{remark}\label{rem:NNchanges}
Theorem~\ref{thm:NN} differs from the statement in paper \cite{NN25} only in that empty
alternatives are removed: there (1.3) and (1.4) also allow $\psi\equiv I\pmod3$ and
$\varphi\equiv I\pmod3$, respectively, and (1.5) and (1.6) also allow $\varphi\equiv I\pmod3$.
These alternatives contain no pair. Indeed, if $X$ is an integer matrix with $\tr(I+3X)=-1$,
then $\tr X=-1$ and $\det(I+3X)=1+3\tr X+9\det X=-2+9\det X\neq1$.
\end{remark}

\section{Braces with socle of rank two}\label{sec:rank2}

In this section we prove Theorem~\ref{thm:A} and determine the multiplicative groups of
$\C{1},\dots,\C{16}$. By Lemma~\ref{lem:socle}, a brace with socle of rank two is a triple
$(\Gam,L,\sigma)$, taken up to conjugation, where $\Gam$ is finite, $L$ is \mbox{$\Gam$-invariant} of
index $|\Gam|$ and $\sigma\colon\Gam\to\Z^{2}/L$ is a bijective cocycle.

\subsection{Invariant subgroups}\label{subsec:lattices}

\begin{lemma}\label{lem:sublattices}
Let $\Gam$ be one of the thirteen finite subgroups of $\GL_{2}(\Z)$ listed in
Section~\ref{subsec:linear}. Then, up to the action of $\Nn(\Gam)$, the \mbox{$\Gam$-invariant}
subgroups of index $|\Gam|$ are those in the second column of Table~\ref{tab:lattices}, and the
subgroups listed for the same $\Gam$ are pairwise inequivalent under $\Nn(\Gam)$. In
particular, if $\Gam$ is $C_{6}$, $D_{3}^{+}$ or $D_{3}^{-}$, then there is no such subgroup.
\end{lemma}

\begin{table}[htbp]
\centering\tabsetup\setlength{\tabcolsep}{3.4pt}
\begin{tabular}{@{}llllllc@{}}
\toprule
$\Gam$ & $L$ & $\Qq=\Z^{2}/L$ & \begin{tabular}[b]{@{}l@{}}Image of\\ the class $[a]$\end{tabular} & Action on $\Qq$ & \begin{tabular}[b]{@{}c@{}}Bijective\\ cocycles\end{tabular} & Braces\\
\midrule
$\{I\}$ & $\Z^{2}$ & $0$ & $0$ & --- & $1$ & $\C{1}$\\
$\{\pm I\}$ & $\Lt{2}{0,1}$ & $\Z/2$ & $a_{2}\pmod2$ & trivial & $1$ & $\C{2}$\\
$\langle R\rangle$ & $\Lt{2}{1,0}$ & $\Z/2$ & $a_{1}\pmod2$ & trivial & $1$ & $\C{3}$\\
 & $\Lt{2}{0,1}$ & $\Z/2$ & $a_{2}\pmod2$ & trivial & $1$ & $\C{4}$\\
 & $\Lt{2}{1,1}$ & $\Z/2$ & $a_{1}+a_{2}\pmod2$ & trivial & $1$ & $\C{5}$\\
$\langle W\rangle$ & $\Lt{2}{1,1}$ & $\Z/2$ & $a_{1}+a_{2}\pmod2$ & trivial & $1$ & $\C{6}$\\
$C_{3}$ & $\Lt{3}{1,1}$ & $\Z/3$ & $a_{1}+a_{2}\pmod3$ & trivial & $2$ & $\C{7}$\\
$C_{4}$ & $2\Z^{2}$ & $(\Z/2)^{2}$ & $a\pmod2$ & $J$: swap & $2$ & $\C{12}$\\
$\Vd$ & $2\Z^{2}$ & $(\Z/2)^{2}$ & $a\pmod2$ & trivial & $6$ & $\C{8},\dots,\C{11}$\\
 & $\Lt{4}{0,1}$ & $\Z/4$ & $a_{2}\pmod4$ & $R,-I$: $-1$;\ $-R$: $1$ & $2$ & $\C{13}$\\
 & $\Lt{4}{2,1}$ & $\Z/4$ & $2a_{1}+a_{2}\pmod4$ & $R,-I$: $-1$;\ $-R$: $1$ & $2$ & $\C{14}$\\
$\Va$ & $2\Z^{2}$ & $(\Z/2)^{2}$ & $a\pmod2$ & $W$: swap;\ $-I$: $1$ & $0$ & ---\\
 & $\Lt{4}{1,-1}$ & $\Z/4$ & $a_{1}-a_{2}\pmod4$ & $W,-I$: $-1$;\ $-W$: $1$ & $2$ & $\C{15}$\\
$D_{4}$ & $2\Lt{2}{1,1}$ & $\Z/4\oplus\Z/2$ & \begin{tabular}[t]{@{}l@{}}$(a_{1}+a_{2}\pmod4,$\\ $\phantom{(}a_{2}\pmod2)$\end{tabular} & non-trivial & $4$ & $\C{16}$\\
$D_{6}$ & $2\Lt{3}{1,1}$ & $(\Z/2)^{2}\oplus\Z/3$ & \begin{tabular}[t]{@{}l@{}}$(a\pmod2,$\\ $\phantom{(}a_{1}+a_{2}\pmod3)$\end{tabular} & non-trivial & $0$ & ---\\
$C_{6}$,\ $D_{3}^{+}$,\ $D_{3}^{-}$ & none & & & & & ---\\
\bottomrule
\end{tabular}
\caption{The pairs $(\Gam,L)$: the \mbox{$\Gam$-invariant} subgroups $L$ of
index $|\Gam|$ up to $\Nn(\Gam)$, a group isomorphic to $\Qq$ with the image of $[a]=a+L$, the
action of generators of $\Gam$ on $\Qq$ (`swap' exchanges the two coordinates), the number of
bijective cocycles $\Gam\to\Qq$, and the braces they define.}
\label{tab:lattices}
\end{table}

Rump \cite[proof of Theorem~3]{Rump-cofinite} also showed that no brace has linear image
$C_{6}$, $D_{3}^{\pm}$ or $D_{6}$.

\begin{proof}
Let $L$ be \mbox{$\Gam$-invariant} with $\ind{\Z^{2}}{L}=|\Gam|$. Then $\Qq=\Z^{2}/L$ is an abelian
group of order $|\Gam|$ generated by two elements. We use three facts.

(T1) For $n\ge1$ the subgroup $L+n\Z^{2}$ is \mbox{$\Gam$-invariant}, and its image in $\Qq$ is $n\Qq$,
so $\Z^{2}/(L+n\Z^{2})\cong\Qq/n\Qq$. In particular, if $n\Qq=0$, then $n\Z^{2}\subseteq L$.

(T2) By (T1), a subgroup of index $2$ contains $2\Z^{2}$, so it is the kernel of one of the
three non-zero linear forms on $\Z^{2}/2\Z^{2}\cong(\Z/2)^{2}$, that is, one of $\Lt{2}{1,0}$,
$\Lt{2}{0,1}$, $\Lt{2}{1,1}$. Let $L$ have index $4$. If $\Qq\cong(\Z/2)^{2}$, then
$2\Z^{2}\subseteq L$ by (T1), so $L=2\Z^{2}$. Otherwise $\Qq\cong\Z/4$ and $L=\Lt{4}{c}$ with
$c\not\equiv0\pmod2$. There are $12$ such vectors $c$ modulo $4$, and $\Lt{4}{c}=\Lt{4}{c'}$ if
and only if $c'\equiv\pm c\pmod4$, which gives the six subgroups $\Lt{4}{c}$ with
\[
c=(0,1),\ (1,0),\ (1,1),\ (1,-1),\ (1,2),\ (2,1).
\]
Every matrix $M\equiv I\pmod2$ fixes every subgroup containing $2\Z^{2}$, as $Ma-a\in2\Z^{2}$.

(T3) By \eqref{eq:Lc}, $\Om$ and $J$ map $\Lt{2}{c_{1},c_{2}}$ to $\Lt{2}{-c_{1}-c_{2},c_{1}}$
and $\Lt{2}{-c_{2},c_{1}}$, respectively. Modulo $2$ the first map permutes $(1,0)$, $(1,1)$,
$(0,1)$ cyclically, and the second fixes only $(1,1)$, so
\begin{equation}\label{eq:index2}
\text{no subgroup of index $2$ is \mbox{$\Om$-invariant}, and only $\Lt{2}{1,1}$ is \mbox{$J$-invariant}.}
\end{equation}

Let $|\Gam|\le2$. For $\Gam=\{I\}$ we have $L=\Z^{2}$. Otherwise $L$ is one of the three
subgroups of index $2$, and since $-I\equiv R\equiv I\pmod2$, all three are invariant under
$\{\pm I\}$ and under $\langle R\rangle$. As $-I$ is central, $\Nn(\{\pm I\})=\GL_{2}(\Z)$, and by
\eqref{eq:Lc} the matrix $W$ exchanges $\Lt{2}{1,0}$ and $\Lt{2}{0,1}$, and $U$ exchanges
$\Lt{2}{1,0}$ and $\Lt{2}{1,1}$. So there is one class for $\{\pm I\}$, represented by
$\Lt{2}{0,1}$. Every $T\in\Nn(\langle R\rangle)$ satisfies $TRT^{-1}=R$, and comparing entries
shows that $T$ is diagonal. So $T\equiv I\pmod2$, and the three subgroups are pairwise
inequivalent for $\langle R\rangle$. Finally, $W$ maps $\Lt{2}{c_{1},c_{2}}$ to
$\Lt{2}{c_{2},c_{1}}$, so only $\Lt{2}{1,1}$ is \mbox{$W$-invariant}.

Let $\Gam=C_{3}$. Then $\Qq\cong\Z/3$, and the automorphism of $\Qq$ induced by $\Om$ has order
dividing $3$ and $|\Aut(\Z/3)|=2$, so it is trivial, that is, $(\Om-I)\Z^{2}\subseteq L$. As
$\det(\Om-I)=3$, both subgroups have index $3$, so $L=(\Om-I)\Z^{2}$. The columns $(-1,1)$ and
$(-1,-2)$ of $\Om-I$ lie in $\Lt{3}{1,1}$, which also has index $3$, and $(\Om-I)\Z^{2}$ is
\mbox{$\Om$-invariant}, since $\Om$ commutes with $\Om-I$. Hence
\begin{equation}\label{eq:Omega}
\parbox{0.86\linewidth}{\centering the only \mbox{$\Om$-invariant} subgroup of index $3$ is
$\Lt{3}{1,1}=(\Om-I)\Z^{2}$, and $\Om$ acts trivially on $\Z^{2}/\Lt{3}{1,1}$.}
\end{equation}

Let $|\Gam|=4$. By (T2), $L$ is $2\Z^{2}$ or one of the six subgroups $\Lt{4}{c}$. For
$\Gam=C_{4}$, suppose that $\Qq\cong\Z/4$. Then $J$ acts on $\Qq$ as $1$ or $-1$, so $J^{2}=-I$
acts trivially. But $-I$ acts as $-1$, so $2\Qq=0$, which is false. Hence $L=2\Z^{2}$, which is
invariant. For $\Gam=\Vd$ and $\Gam=\Va$, invariance means \mbox{$R$-invariance} and \mbox{$W$-invariance},
respectively, since $-I$ fixes every subgroup. By \eqref{eq:Lc}, $R$ and $W$ map
$\Lt{4}{c_{1},c_{2}}$ to $\Lt{4}{c_{1},-c_{2}}$ and to $\Lt{4}{c_{2},c_{1}}$. So $\Lt{4}{c}$ is
\mbox{$R$-invariant} if and only if $2c_{1}\equiv0$ or $2c_{2}\equiv0\pmod4$, which leaves
$c=(0,1),(1,0),(1,2),(2,1)$, and \mbox{$W$-invariant} if and only if $c_{2}\equiv\pm c_{1}\pmod4$,
which leaves $c=(1,1),(1,-1)$.

Let $T\in\Nn(\Vd)$. Conjugation by $T$ permutes the elements $R$ and $-R$ of $\Vd$ of
determinant $-1$, and hence their \mbox{$(+1)$-eigenlines} $\R e_{1}$ and $\R e_{2}$. As $Te_{1}$ and
$Te_{2}$ are primitive, $T$ is a signed permutation matrix. Conversely, the signed permutation
matrices are generated by the diagonal ones, which commute with $\Vd$, and by $W$, which
satisfies $WRW=-R$. Hence
\begin{equation}\label{eq:NVd}
\Nn(\Vd)\ \text{is the group of signed permutation matrices.}
\end{equation}
Such a matrix satisfies $(T^{-1})^{\top}=T$, so by \eqref{eq:Lc} it maps $\Lt{4}{c}$ to
$\Lt{4}{Tc}$, where $Tc$ arises from $c$ by a permutation and sign changes of the entries.
Taking $T=W$, the subgroup $\Lt{4}{1,0}$ is equivalent to $\Lt{4}{0,1}$, and $\Lt{4}{1,2}$ to
$\Lt{4}{2,1}$. The subgroups $\Lt{4}{0,1}$ and $\Lt{4}{2,1}$ are inequivalent, since $T(0,1)$
has an entry $0$ and $\pm(2,1)$ has no entry $\equiv0\pmod4$, and $2\Z^{2}$ is not equivalent to
them, since its quotient is not cyclic. For $\Va$, the matrix $R$ normalises $\Va$, as
$RWR=-W$, and it maps $\Lt{4}{1,1}$ to $\Lt{4}{1,-1}$. Again $2\Z^{2}$ and $\Lt{4}{1,-1}$ are
inequivalent.

Let $|\Gam|=6$. Each of the groups $C_{6}$, $D_{3}^{+}$, $D_{3}^{-}$ contains $\Om$, for $C_{6}$
because $\Om=(-\Om)^{4}$. If $L$ exists, then $\Qq$ is abelian of order $6$, hence cyclic, so
$|\Qq/2\Qq|=2$, and by (T1) the subgroup $L+2\Z^{2}$ is \mbox{$\Om$-invariant} of index $2$, contrary
to \eqref{eq:index2}.

Let $\Gam=D_{4}$. Then $\Qq$ is $\Z/8$ or $\Z/4\oplus\Z/2$. If $\Qq\cong\Z/8$, then $J$ acts as
multiplication by a unit $u$ modulo $8$, and $u^{2}\equiv1\pmod8$, so $J^{2}=-I$ acts trivially,
which is false as for $C_{4}$. Hence $|\Qq/2\Qq|=4$, and by (T1) the subgroup $L+2\Z^{2}$ has
index $4$ and contains $2\Z^{2}$, so $L\subseteq2\Z^{2}$. Put $L_{1}=\{b\in\Z^{2}:2b\in L\}$.
Then $L=2L_{1}$, and $\ind{\Z^{2}}{L_{1}}=8/4=2$. As $L_{1}$ is \mbox{$J$-invariant},
$L_{1}=\Lt{2}{1,1}$ by \eqref{eq:index2}. Conversely, $\Lt{2}{1,1}$ is invariant under $J$ by
\eqref{eq:index2} and under $R\equiv I\pmod2$ by (T2), and hence so is $2\Lt{2}{1,1}$.

Let $\Gam=D_{6}$. Write $\Qq=\Qq_{2}\oplus\Qq_{3}$ with $|\Qq_{2}|=4$ and $|\Qq_{3}|=3$. Then
$3\Qq=\Qq_{2}$ and $4\Qq=\Qq_{3}$, so by (T1) the \mbox{$\Gam$-invariant} subgroups $L'=L+3\Z^{2}$ and
$L''=L+4\Z^{2}$ have index $3$ and $4$, and $L=L'\cap L''$, since the image of $L'\cap L''$ in
$\Qq$ lies in $\Qq_{2}\cap\Qq_{3}=0$. As $\Om=(-\Om)^{4}\in\Gam$, \eqref{eq:Omega} gives
$L'=\Lt{3}{1,1}$. If $\Z^{2}/L''$ were cyclic, then $L''+2\Z^{2}$ would be an \mbox{$\Om$-invariant}
subgroup of index $2$ by (T1), contrary to \eqref{eq:index2}. Hence $L''=2\Z^{2}$ by (T2), and
\begin{equation}\label{eq:D6L}
L=\Lt{3}{1,1}\cap2\Z^{2}=\{2b:\ 2(b_{1}+b_{2})\equiv0\pmod3\}=2\Lt{3}{1,1}.
\end{equation}
Conversely, $\Lt{3}{1,1}$ is invariant under $\Om$, $-I$ and $W$, and hence so is
$2\Lt{3}{1,1}$.
\end{proof}

\subsection{\texorpdfstring{Proof of Theorem~\ref{thm:A}}{Proof of Theorem A}}\label{subsec:proofA}

The number sixteen is due to \cite[Table~7.1]{LSZ26}, where it is found by computer from
\cite[Theorem~4.4]{LSZ26}. Our proof was obtained independently.

\begin{proof}
We go through the pairs $(\Gam,L)$ of Table~\ref{tab:lattices}. The map in its fourth column
is a surjective homomorphism from $\Z^{2}$ onto the group in the third column with kernel $L$,
which is clear if this group is cyclic or $L=2\Z^{2}$ and is checked below for $D_{4}$ and
$D_{6}$. So it identifies $\Qq$ with this group, and the action of $M\in\Gam$ on $\Qq$ is read
off from $Ma$.

\emph{Step~1.} The action of $\Gam$ on $\Qq$ is trivial if $|\Gam|\le2$, because then
$|\Qq|\le2$, if $(\Gam,L)=(C_{3},\Lt{3}{1,1})$, by \eqref{eq:Omega}, and if
$(\Gam,L)=(\Vd,2\Z^{2})$, because every element of $\Vd$ is $\equiv I\pmod2$. In these cases
\eqref{eq:cocycle} says that $\sigma$ is a homomorphism, so the bijective cocycles are the group
isomorphisms $\Gam\to\Qq$, and we describe them by $\pi=\sigma^{-1}$.
\begin{itemize}[leftmargin=*]
\item The group $\Gam=\{I\}$ gives the brace $\C{1}$, with $a\circ b=a+b$.
\item Let $\Gam=\{I,M\}$ and $L=\Lt{2}{c}$. Then the unique isomorphism $\pi\colon\Z/2\to\Gam$
gives $\lam_{a}=M^{c_{1}a_{1}+c_{2}a_{2}}$, and the five pairs with $|\Gam|=2$ give
$\C{2},\dots,\C{6}$.
\item Let $\Gam=C_{3}$. Then the two isomorphisms $\sigma_{\pm}$, given by
$\sigma_{\pm}(\Om^{n})=\pm n$, are exchanged by $\sigma\mapsto\sigma^{-I}=-\sigma$, and
$\sigma_{+}$ gives $\lam_{a}=\Om^{a_{1}+a_{2}}$, that is, the brace $\C{7}$.
\item Let $\Gam=\Vd$ and $L=2\Z^{2}$. Then an isomorphism $\pi\colon\Qq\to\Vd$ is given by the
ordered pair $(\pi([e_{1}]),\pi([e_{2}]))$ of distinct elements of $\{-I,R,-R\}$, and
$\lam_{a}=\pi([e_{1}])^{a_{1}}\pi([e_{2}])^{a_{2}}$. Every matrix fixes $2\Z^{2}$, so the
isomorphism classes are the orbits of $\Nn(\Vd)$, the group of signed permutation matrices by
\eqref{eq:NVd}. Each of them is diagonal or the product of $W$ and a diagonal matrix. A
diagonal matrix commutes with $\Vd$ and acts trivially on $\Qq$, so by \eqref{eq:piT} it fixes
every $\pi$. The matrix $W$ exchanges $[e_{1}]$ and $[e_{2}]$, and $WRW=-R$, so
$\pi^{W}([e_{1}])=W\pi([e_{2}])W$ and $\pi^{W}([e_{2}])=W\pi([e_{1}])W$. Hence $W$ fixes the
pairs $(R,-R)$ and $(-R,R)$, exchanges $(R,-I)$ with $(-I,-R)$, and exchanges $(-I,R)$ with
$(-R,-I)$. The representatives $(-I,R)$, $(R,-I)$, $(R,-R)$, $(-R,R)$ give the braces
$\C{8}$, $\C{9}$, $\C{10}$, $\C{11}$.
\end{itemize}

\emph{Step~2.} Let $\Gam=C_{4}$ and $L=2\Z^{2}$. As $J\equiv W\pmod2$, the matrix $J$ acts on
$\Qq=(\Z/2)^{2}$ as the swap $W$. Since $J^{2}=-I$, we have $S_{4}(J)=(I+J)(I+J^{2})=0$, so by
Lemma~\ref{lem:presentation} for the presentation $\langle J\mid J^{4}\rangle$ every $x\in\Qq$
is the value $\sigma(J)$ of a unique cocycle, given by $\sigma(J^{i})=S_{i}(J)x$. As
$S_{2}(J)=I+J$ and $S_{3}(J)=J$ act as $I+W$ and $W$, the values of $\sigma$ are $0$, $x$,
$x+Wx$ and $Wx$. They are distinct if and only if $x\neq Wx$, that is, $x\in\{(1,0),(0,1)\}$.
The matrix $R$ normalises $C_{4}$, as $RJR=J^{-1}$, fixes $2\Z^{2}$ and acts trivially on
$\Qq$. So by \eqref{eq:sigmaT}, $\sigma^{R}(J)=R\sigma(J^{3})=Wx$, and the two bijective
cocycles are exchanged. For $x=(1,0)$ the values at $I$, $J$, $J^{2}$, $J^{3}$ are $(0,0)$,
$(1,0)$, $(1,1)$, $(0,1)$, so $\lam_{a}=J^{\theta(a)}$, which is the brace $\C{12}$.

\emph{Step~3.} Let $\Gam=\Vd$ and $L=\Lt{4}{0,1}$, so that $\Qq\cong\Z/4$ via
$[a]\mapsto a_{2}\pmod4$. As $Ra=(a_{1},-a_{2})$ and $-Ra=(-a_{1},a_{2})$, the elements $R$ and
$-I$ act as $-1$, and $-R$ acts trivially. We use the presentation
$\langle R,-R\mid R^{2},(-R)^{2},(R\cdot(-R))^{2}\rangle$ and put $x=\sigma(R)$ and
$x'=\sigma(-R)$. By Lemma~\ref{lem:presentation}, the relators $R^{2}$ and $(R\cdot(-R))^{2}$
impose no condition, as $I+R$ and $I+(-I)$ act as $0$, and $(-R)^{2}$ gives $2x'=0$. The values
of $\sigma$ at $I$, $R$, $-R$, $-I$ are $0$, $x$, $x'$ and $\sigma(R)+R\sigma(-R)=x-x'$. They
are distinct if and only if $x'=2$ and $x$ is odd. Since $\Gam$ is abelian and $R\in\Gam$, the
map $\sigma\mapsto\sigma^{R}=R\sigma=-\sigma$ exchanges the two bijective cocycles. For $x=1$
the values are $0,1,2,3$, so $\lam_{a}=\Lambda(a_{2})$, which is the brace $\C{13}$. For
$L=\Lt{4}{2,1}$ we identify $\Qq$ with $\Z/4$ via $[a]\mapsto2a_{1}+a_{2}\pmod4$. As
$2a_{1}\equiv-2a_{1}\pmod4$, the elements of $\Vd$ act as before, and the same computation gives
$\lam_{a}=\Lambda(2a_{1}+a_{2})$, which is the brace $\C{14}$.

\emph{Step~4.} Let $\Gam=\Va$. For $L=2\Z^{2}$, the element $-I$ acts trivially on
$\Qq=(\Z/2)^{2}$, and $W$ and $-W$ act as the swap. We use the presentation
$\langle -I,W\mid(-I)^{2},W^{2},(-W)^{2}\rangle$ and put $x=\sigma(-I)$ and $x'=\sigma(W)$.
Then $\sigma(-W)=x+x'$, and the relators $W^{2}$ and $(-W)^{2}$ give $(I+W)x'=0$ and
$(I+W)(x+x')=0$. So $x$ and $x'$ are fixed by the swap, all values of $\sigma$ lie in
$\{(0,0),(1,1)\}$, and no cocycle is bijective. For $L=\Lt{4}{1,-1}$ we identify $\Qq$ with
$\Z/4$ via $[a]\mapsto a_{1}-a_{2}\pmod4$. Then $W$ and $-I$ act as $-1$, and $-W$ acts
trivially, so Step~3 with $R,-R$ replaced by $W,-W$ gives $\lam_{a}=\Lambda'(a_{1}-a_{2})$,
which is the brace $\C{15}$.

\emph{Step~5.} Let $\Gam=D_{4}$ and $L=2\Lt{2}{1,1}$, so that
$L=\{a:\ a_{1},a_{2}\ \text{even},\ a_{1}+a_{2}\equiv0\pmod4\}$. The homomorphism
$\Z^{2}\to\Z/4\oplus\Z/2$, $a\mapsto(a_{1}+a_{2}\pmod4,\ a_{2}\pmod2)$, is surjective, since
$e_{1}\mapsto(1,0)$ and $e_{1}-e_{2}\mapsto(0,1)$, and its kernel is $L$. We write the elements of
$\Qq=\Z/4\oplus\Z/2$ as pairs $(u,t)$, and $(u,t)$ is the class of the vector
$(u+t)e_{1}-te_{2}$. Applying $J$ and $R$ to it, we get
\[
  J(u,t)=(u+2t,\ u+t),\qquad R(u,t)=(u+2t,\ t),\qquad RJ(u,t)=(-u,\ u+t).
\]
We use the presentation $\langle J,R\mid J^{4},R^{2},(RJ)^{2}\rangle$ and write
$\sigma(J)=(x_{1},x_{2})$ and $\sigma(R)=(x_{3},x_{4})$. The relator $J^{4}$ imposes no
condition, since $S_{4}(J)=0$ as in Step~2. As $(I+R)(u,t)=(2u+2t,\ 0)$, the relator $R^{2}$
gives $x_{3}\equiv x_{4}\pmod2$. As
$\sigma(RJ)=\sigma(R)+R\sigma(J)=(x_{1}+x_{3}+2x_{2},\ x_{2}+x_{4})$ and $(I+RJ)(u,t)=(0,\ u)$,
the relator $(RJ)^{2}$ gives $x_{1}\equiv x_{3}\pmod2$. So there are $16$ cocycles, with
$x_{1}\in\Z/4$ and $x_{2}\in\Z/2$ arbitrary, $x_{3}\in\{x_{1},x_{1}+2\}$ and
$x_{4}\equiv x_{1}\pmod2$.

The fixed points of $J$ in $\Qq$ are $(0,0)$ and $(2,0)$, and they are also fixed by $R$. So by
Lemma~\ref{lem:inner}(a) the maps $\delta_{x}$ with $x\in\Qq$ form a group $\mathcal B$ of order
$4$. For $x=(u,t)$ we have $\delta_{x}(J)=(2t,\ u)$ and $\delta_{x}(R)=(2t,\ 0)$, so adding
$\delta_{x}$ changes $(x_{1},x_{2},x_{3},x_{4})$ to $(x_{1}+2t,\ x_{2}+u,\ x_{3}+2t,\ x_{4})$.
Hence each coset of $\mathcal B$ contains exactly one cocycle with $x_{2}=0$ and
$x_{1}\in\{0,1\}$. Listing $(x_{1},x_{2};\,x_{3},x_{4})$, these four cocycles are
\[
  \sigma^{(1)}\colon\ (0,0;\,0,0),\qquad \sigma^{(2)}\colon\ (0,0;\,2,0),\qquad
  \sigma^{(3)}\colon\ (1,0;\,1,1),\qquad \sigma^{(4)}\colon\ (1,0;\,3,1).
\]
By Lemma~\ref{lem:inner}(b),(c), each coset consists either of bijective cocycles that define
isomorphic braces or of non-bijective cocycles, so it suffices to test
$\sigma^{(1)},\dots,\sigma^{(4)}$. For $\sigma^{(1)}$ and $\sigma^{(2)}$, $\sigma(J)=0=\sigma(I)$.
For $\sigma^{(3)}$ and $\sigma^{(4)}$, since $S_{3}(J)=J$,
\[
  \sigma(J^{2})=(I+J)(1,0)=(2,1),\qquad \sigma(J^{3})=J(1,0)=(1,1),
\]
so $\sigma^{(3)}(J^{3})=\sigma^{(3)}(R)$. For $\sigma^{(4)}$ we have
$\sigma(J^{i}R)=\sigma(J^{i})+J^{i}(3,1)$, where $J(3,1)=(1,0)$, $J^{2}(3,1)=(1,1)$ and
$J^{3}(3,1)=(3,0)$. As $-R=J^{2}R$, $W=JR$ and $-W=J^{3}R$, this gives
\[
\begin{array}{c|cccccccc}
M & I & J & -I & J^{3} & R & -R & W & -W\\ \hline
\sigma^{(4)}(M) & (0,0) & (1,0) & (2,1) & (1,1) & (3,1) & (3,0) & (2,0) & (0,1)
\end{array}
\]
which are the eight elements of $\Qq$. Hence there is exactly one brace. As the vector
$(u+t)e_{1}-te_{2}$ has $a_{1}\equiv u+t$, $a_{2}\equiv t\pmod2$ and $a_{1}+a_{2}=u$, these
values give Table~\ref{tab:d4}, and the brace is $\C{16}$.

\emph{Step~6.} Let $\Gam=D_{6}$ and $L=2\Lt{3}{1,1}$. By \eqref{eq:D6L}, $L$ is the kernel of
$\Z^{2}\to(\Z/2)^{2}\oplus\Z/3$, $a\mapsto(a\pmod2,\ a_{1}+a_{2}\pmod3)$, and this map is
surjective by the Chinese remainder theorem. Suppose that $\sigma\colon\Gam\to\Qq$ is a
bijective cocycle. The subgroup $L'=\Lt{3}{1,1}$ is \mbox{$\Gam$-invariant} and contains $L$ with
index $4$. Let $\mathrm{pr}\colon\Qq\to\Z^{2}/L'\cong\Z/3$ be the projection. Then
$\bar\sigma=\mathrm{pr}\circ\sigma$ is a cocycle. The subgroup $\Gam_{0}=\langle\Om,W\rangle$ of
order $6$ acts trivially on $\Z^{2}/L'$, by \eqref{eq:Omega} and because $W$ preserves
$a_{1}+a_{2}$, so $\bar\sigma$ is a homomorphism on $\Gam_{0}$. From
$2\bar\sigma(W)=\bar\sigma(W^{2})=0$ we get $\bar\sigma(W)=0$, and then $W\Om W=\Om^{-1}$ gives
$\bar\sigma(\Om)=\bar\sigma(\Om^{-1})=-\bar\sigma(\Om)$, so $\bar\sigma(\Om)=0$. Hence $\sigma$ maps the six
elements of $\Gam_{0}$ into the set $\ker\mathrm{pr}=L'/L$ of four elements, a contradiction. So
no brace has linear image $D_{6}$, and by Lemma~\ref{lem:sublattices} none has linear image
$C_{6}$, $D_{3}^{+}$ or $D_{3}^{-}$.

We now show that every brace with socle of rank two is isomorphic to one of
$\C{1},\dots,\C{16}$. Let $A$ have socle of rank two and triple $(\Gam,L,\sigma)$. By
Lemma~\ref{lem:socle}(a), $\Gam$ is finite and $\ind{\Z^{2}}{L}=|\Gam|$. By
Lemma~\ref{lem:socle}(c) we may conjugate the triple so that $\Gam$ is one of the thirteen
groups, and then, by an element of $\Nn(\Gam)$ and Lemma~\ref{lem:sublattices}, so that $L$ is
listed in Table~\ref{tab:lattices}. Then $\sigma$ lies in the orbit of one
of the cocycles chosen in \mbox{Steps~1--5}, so $A\cong\C{i}$ for some $i$.

Next we show that the braces $\C{1},\dots,\C{16}$ are pairwise non-isomorphic. Let
$\C{i}\cong\C{i'}$, and let $(\Gam,L,\sigma)$ and $(\Gam',L',\sigma')$
be their triples constructed above. By Lemma~\ref{lem:socle}(c), some $T$ satisfies
$T\Gam T^{-1}=\Gam'$, $TL=L'$ and $\sigma^{T}=\sigma'$. The thirteen groups are pairwise
non-conjugate, so $\Gam=\Gam'$ and $T\in\Nn(\Gam)$, and then $L=L'$ by
Lemma~\ref{lem:sublattices}. For each pair $(\Gam,L)$ we found the orbits of the whole group
$\{T\in\Nn(\Gam):TL=L\}$, so $i=i'$.

It remains to compute the invariants in Table~\ref{tab:rank2}. By Lemma~\ref{lem:socle}(b), $\C{i}$ has the linear image and the socle of
its pair, as stated in Table~\ref{tab:rank2}, and by \eqref{eq:gens}, $A^{2}$ and $\Fix(A)$ can
be computed from generators of $\Gam$. We have $(-I-I)\Z^{2}=2\Z^{2}$, $(R-I)\Z^{2}=2\Z e_{2}$,
$(W-I)\Z^{2}=\Z(1,-1)$, $(\Om-I)\Z^{2}=\Lt{3}{1,1}$ by \eqref{eq:Omega}, and
$(J-I)\Z^{2}=\Lt{2}{1,1}$, since $J-I=\begin{psmallmatrix*}[r]-1&-1\\1&-1\end{psmallmatrix*}$
has determinant $2$ and columns in $\Lt{2}{1,1}$. This gives the column $A^{2}$ of
Table~\ref{tab:rank2}. For instance, $A^{2}=2\Z^{2}+\Z(1,-1)=\Lt{2}{1,1}$ for $\C{15}$. Finally,
$\Fix(A)$ is $\Z^{2}$ for $\C{1}$, $\Z e_{1}$ for $\C{3}$, $\C{4}$, $\C{5}$, and $\Z(1,1)$ for
$\C{6}$. In all other cases $\Gam$ contains $-I$, $\Om$ or $J$, which fix no non-zero vector,
so $\Fix(A)=0$.
\end{proof}

\begin{corollary}\label{cor:cofinitelamhom}
Let $A$ be a brace on $\Z^{2}$ with socle of rank two. Then $A$ is \mbox{$\lambda$-homomorphic} if and
only if $A$ is isomorphic to one of $\C{1},\dots,\C{11}$.
\end{corollary}

\begin{proof}
By Lemma~\ref{lem:iso}, being \mbox{$\lambda$-homomorphic} is an isomorphism invariant. By
Proposition~\ref{prop:lamhom}, the brace $\C{i}$ is \mbox{$\lambda$-homomorphic} if and only if $\Gam$
acts trivially on $\Qq$. This holds for $\C{1},\dots,\C{11}$ by Step~1 of the proof of
Theorem~\ref{thm:A}, and it fails for $\C{12}$, where $J$ acts as the swap, for $\C{13}$ and
$\C{14}$, where $R$ acts as $-1$, for $\C{15}$, where $W$ acts as $-1$, and for $\C{16}$, where
$J(1,0)=(1,1)$.
\end{proof}

\subsection{Multiplicative groups}\label{subsec:groups2}

\begin{proposition}\label{prop:groups2}
Let $A$ be one of the braces $\C{1},\dots,\C{16}$. Then $A^{\circ}$ is isomorphic to the
wallpaper group given for $A$ in Table~\ref{tab:rank2}.
\end{proposition}

\begin{table}[htbp]
\centering\tabsetup
\begin{tabular}{@{}lllll@{}}
\toprule
Brace & $\lam_{a}$ & $\lam_{a}=R$ if and only if & $\lam_{a}=-R$ if and only if & Realised by mirrors\\
\midrule
$\C{8}$ & $\diag\bigl((-1)^{a_{1}},(-1)^{a_{1}+a_{2}}\bigr)$ & $a_{1}$ even, $a_{2}$ odd & $a_{1}$, $a_{2}$ odd & $R$ only\\
$\C{9}$ & $\diag\bigl((-1)^{a_{2}},(-1)^{a_{1}+a_{2}}\bigr)$ & $a_{1}$ odd, $a_{2}$ even & $a_{1}$, $a_{2}$ odd & neither\\
$\C{10}$ & $\diag\bigl((-1)^{a_{2}},(-1)^{a_{1}}\bigr)$ & $a_{1}$ odd, $a_{2}$ even & $a_{1}$ even, $a_{2}$ odd & neither\\
$\C{11}$ & $\diag\bigl((-1)^{a_{1}},(-1)^{a_{2}}\bigr)$ & $a_{1}$ even, $a_{2}$ odd & $a_{1}$ odd, $a_{2}$ even & both\\
\bottomrule
\end{tabular}
\caption{Reflections and mirrors in the braces $\C{8},\dots,\C{11}$.}
\label{tab:mirrors}
\end{table}

\begin{proof}
By Proposition~\ref{prop:affine}, $A^{\circ}$ is isomorphic to the wallpaper group of the maps
$f_{a}$, with point group $\Gam_{A}$ and translation lattice $\Soc(A)$. We apply
Proposition~\ref{prop:recognition} and the description of mirrors after
Proposition~\ref{prop:affine}. For $\C{1}$, $\C{2}$, $\C{7}$ and $\C{12}$,
Proposition~\ref{prop:recognition}(a) applies. Since
\[
(I+R)a=2a_{1}e_{1},\qquad (I-R)a=2a_{2}e_{2},\qquad (I\pm W)a=(a_{1}\pm a_{2})(1,\pm1),
\]
$R$ is realised by a mirror if and only if $a_{1}=0$ for some $a$ with $\lam_{a}=R$, and then
the axis is the line $v_{2}=a_{2}/2$. Similarly, $-R$ is realised if and only if $a_{2}=0$ for
some $a$ with $\lam_{a}=-R$, with the axis $v_{1}=a_{1}/2$, and $\pm W$ is realised if and only
if $a_{1}\pm a_{2}=0$ for some $a$ with $\lam_{a}=\pm W$.

We first treat the braces whose point group has order two. In $\C{3}$, $\lam_{a}=R$ means that $a_{1}$ is odd, so $R$ is
not realised, and the group is $\wg{pg}$. In $\C{4}$ and $\C{5}$, $\lam_{(0,1)}=R$, so $R$ is
realised. The socle $\Lt{2}{0,1}=\Z e_{1}\oplus2\Z e_{2}$ of $\C{4}$ is the sum of its
eigenlattices $\Z e_{1}$ and $2\Z e_{2}$, so the group is $\wg{pm}$. The eigenlattices
$2\Z e_{1}$ and $2\Z e_{2}$ of $R$ in the socle $\Lt{2}{1,1}$ of $\C{5}$ have the sum
$2\Z^{2}\neq\Lt{2}{1,1}$, so the group is $\wg{cm}$. In $\C{6}$, $\lam_{a}=W$ means that
$a_{1}+a_{2}$ is odd, so $W$ is not realised, and the group is $\wg{pg}$.

For the braces $\C{8},\dots,\C{11}$ we obtain the second column of Table~\ref{tab:mirrors}
by writing $-I$, $R$, $-R$ as diagonal matrices, for instance,
$(-I)^{a_{1}}R^{a_{2}}=\diag\bigl((-1)^{a_{1}},(-1)^{a_{1}+a_{2}}\bigr)$ for $\C{8}$. The third
and fourth columns follow. They are parity conditions, so $R$ is realised if and only if the third
column allows $a_{1}$ to be even, and $-R$ is realised if and only if the fourth column allows
$a_{2}$ to be even. This gives the last column, so the group of $\C{8}$ is $\wg{pmg}$, and the
groups of $\C{9}$ and $\C{10}$ are $\wg{pgg}$. In $\C{11}$ the mirror axes are the lines
$v_{2}\in\frac12+\Z$ and $v_{1}\in\frac12+\Z$, and the rotation centres are the points $a/2$
with $a_{1}$ and $a_{2}$ odd, which lie on them, so the group is $\wg{pmm}$.

Finally, we treat the braces $\C{13},\dots,\C{16}$. In $\C{13}$, $\lam_{(0,1)}=\Lambda(1)=R$, so $R$ is
realised, while $\lam_{a}=-R$ means that $a_{2}\equiv2\pmod4$, so $-R$ is not, and the group is
$\wg{pmg}$. In $\C{14}$, $\lam_{a}=R$ with $a_{1}=0$ means that $a_{2}\equiv1\pmod4$, and
$\lam_{a}=-R$ with $a_{2}=0$ means that $a_{1}$ is odd. So both are realised, with the axes
$v_{2}\in\frac12+2\Z$ and $v_{1}\in\frac12+\Z$. Since $\lam_{(2,3)}=\Lambda(7)=-I$, the point
$(1,\frac32)$ is a rotation centre, and it lies on no axis, so the group is $\wg{cmm}$. In
$\C{15}$, $\lam_{a}=W$ means that $a_{1}-a_{2}\equiv1\pmod4$, so $a_{1}+a_{2}$ is odd, and
$\lam_{a}=-W$ means that $a_{1}-a_{2}\equiv2\pmod4$. So neither reflection is realised, and
the group is $\wg{pgg}$. In $\C{16}$, by Table~\ref{tab:d4}, $\lam_{(0,-1)}=R$ and
$\lam_{(-1,0)}=-R$, so $R$ and $-R$ are realised. If $\lam_{a}=W$, then $a_{1}$ and $a_{2}$ are
even and $a_{1}+a_{2}\equiv2\pmod4$. If $\lam_{a}=-W$, then $a_{1}$ and $a_{2}$ are odd and
$a_{1}+a_{2}\equiv0\pmod4$, so $a_{1}-a_{2}=(a_{1}+a_{2})-2a_{2}\equiv2\pmod4$. So $W$ and $-W$
are not realised, and the group is $\wg{p4g}$.
\end{proof}

\paragraph{Algorithm A.}
Let $A$ be a brace on $\Z^{2}$ with socle of rank two. Conjugate its triple $(\Gam,L,\sigma)$ so
that $\Gam$ is one of the thirteen groups and $L$ is listed in Table~\ref{tab:lattices}. If $(\Gam,L)\neq(\Vd,2\Z^{2})$, then $A$ is isomorphic to the brace of
Table~\ref{tab:lattices} for $(\Gam,L)$. Otherwise $A\cong\C{8}$, $\C{9}$, $\C{10}$ or
$\C{11}$ if $(\lam_{e_{1}},\lam_{e_{2}})$ lies in $\{(-I,R),(-R,-I)\}$,
$\{(R,-I),(-I,-R)\}$, $\{(R,-R)\}$ or $\{(-R,R)\}$, respectively.

\subsection{Comparison with earlier work}\label{subsec:rump}

Rump \cite{Rump-cofinite} uses right braces, $a\circ b=a^{b}+b$, and passing to the opposite
multiplicative group gives a left brace with $\lam_{b}(a)=a^{b}$. Rump does not count braces.
Translated into our conventions, his examples realise fourteen of the sixteen braces. Namely,
$\C{1}$, $\C{3}$, $\C{4}$, $\C{11}$ are the semidirect products in his display (21), $\C{2}$,
$\C{5}$, $\C{10}$, $\C{14}$ are his Examples 9, 11, 7, 10, $\C{8}$ and $\C{13}$ are the two
braces of his Example~8, $\C{6}$ is the structure group of the non-trivial two-element cycle set
in his Section~5, and $\C{7}$, $\C{12}$, $\C{16}$ occur in the proof of his Theorem~3. The
braces $\C{9}$ and $\C{15}$ do not occur in paper
\cite{Rump-cofinite}. His table of the quotients $\Z^{2}/\Soc(A)$ at the end of his Section~6 lists
only $(\Z/2)^{2}$ for $\wg{pgg}$, and his wording indicates that it is not meant to be
complete.

Our results agree with \cite[Table~7.3]{LSZ26}, which gives the number of braces for each
wallpaper group and each quotient $\Z^{2}/\Soc(A)$, computed there with the package CARAT.
Comparing these quotients with Rump's table, paper \cite{LSZ26} finds that $\C{15}$, with group
$\wg{pgg}$ and quotient $\Z/4$, is missing \cite[Remark~7.1]{LSZ26}. The brace $\C{9}$ has the
same group and quotient as $\C{10}$, which is Rump's Example~7, so it cannot be detected in
this way.

\FloatBarrier

\section{Braces with socle of rank one}\label{sec:rank1}

In this section we prove Theorems~\ref{thm:B} and~\ref{thm:C} and Corollary~\ref{cor:D}. After
a change of basis the socle is $m\Z e_{1}$, and the linear image is an infinite cyclic or
dihedral group of upper triangular matrices. The braces with socle of rank one were also
classified by Rump \cite{Rump-noncofinite}. Our proof is independent of his and uses different
methods.

\subsection{The linear image}\label{subsec:setup1}

Let $\Pp$ be the group of upper triangular matrices in $\GL_{2}(\Z)$. For $M\in\Pp$ we write
\[
  M=\begin{pmatrix*}[r]\varepsilon_{1}(M)&\kappa(M)\\0&\varepsilon_{2}(M)\end{pmatrix*},
  \qquad\text{where }\varepsilon_{1}(M),\varepsilon_{2}(M)\in\{\pm1\}\text{ and }\kappa(M)\in\Z .
\]
The maps $\varepsilon_{1},\varepsilon_{2}\colon\Pp\to\{\pm1\}$ are homomorphisms, and the
elements of $\Pp$ with $(\varepsilon_{1},\varepsilon_{2})$ equal to $(1,1)$, $(1,-1)$,
$(-1,-1)$, $(-1,1)$ are the matrices $U^{i}$, $RU^{i}$, $-U^{i}$, $-RU^{i}$ with $i\in\Z$,
respectively. For $m\ge1$ the group $\Pp$ acts on $\Z/m\oplus\Z$ by
\begin{equation}\label{eq:Pact}
  M(x,t)=\bigl(\varepsilon_{1}(M)x+\kappa(M)t,\ \varepsilon_{2}(M)t\bigr).
\end{equation}
Let $\Gam\le\Pp$. Then a map $\sigma=(\sigma_{1},\sigma_{2})\colon\Gam\to\Z/m\oplus\Z$ is a
cocycle if and only if, for all $M,N\in\Gam$,
\begin{equation}\label{eq:split}
\begin{aligned}
  \sigma_{2}(MN)&=\sigma_{2}(M)+\varepsilon_{2}(M)\,\sigma_{2}(N),\\
  \sigma_{1}(MN)&=\sigma_{1}(M)+\varepsilon_{1}(M)\,\sigma_{1}(N)+\kappa(M)\,\sigma_{2}(N),
\end{aligned}
\end{equation}
and $\sigma$ is bijective if and only if each fibre $\sigma_{2}^{-1}(t)$ has exactly $m$ elements,
on which $\sigma_{1}$ is injective.

\begin{lemma}\label{lem:setup1}
Let $A$ be a brace on $\Z^{2}$ with $\rk\Soc(A)=1$, and let $(\Gam,L,\sigma)$ be its triple.
Then, after conjugating the triple by some $T\in\GL_{2}(\Z)$, the following hold.
\begin{enumerate}[label=\textup{(\alph*)},leftmargin=*]
\item $L=m\Z e_{1}$ for some $m\ge1$, and $\Gam\le\Pp$.
\item The map $[a]\mapsto(a_{1}\pmod m,\ a_{2})$ identifies $\Qq=\Z^{2}/L$ with $\Z/m\oplus\Z$,
and the action of $\Gam$ on $\Qq$ becomes \eqref{eq:Pact}. In particular, $\Gam$ is infinite.
\end{enumerate}
\end{lemma}

\begin{proof}
(a) The integer points of $\Q L$ form a subgroup $\Z g$ with $g$ primitive. Choose
$T\in\GL_{2}(\Z)$ with $Tg=e_{1}$. By Lemma~\ref{lem:socle}(c) we may conjugate by $T$, and then
$L=m\Z e_{1}$ with $m\ge1$. For $M\in\Gam$ we have $ML=L$ by Lemma~\ref{lem:socle}(a), so
$Me_{1}=\pm e_{1}$, and $M\in\Pp$ as $\det M=\pm1$.

(b) Vectors $a,b$ lie in the same coset of $m\Z e_{1}$ if and only if
$a_{1}\equiv b_{1}\pmod m$ and $a_{2}=b_{2}$, and
$Ma=(\varepsilon_{1}(M)a_{1}+\kappa(M)a_{2},\ \varepsilon_{2}(M)a_{2})$. Finally, $\Qq$ is
infinite and $\sigma\colon\Gam\to\Qq$ is a bijection.
\end{proof}

\begin{lemma}\label{lem:unipotent}
Let $A$ be as in Lemma~\ref{lem:setup1}, and write $\sigma=(\sigma_{1},\sigma_{2})$. Then the
following hold.
\begin{enumerate}[label=\textup{(\alph*)},leftmargin=*]
\item There is a unique $k\ge1$ with $\Gam\cap\langle U\rangle=\langle U^{k}\rangle$. Moreover,
$\alpha=\sigma_{2}(U^{k})$ is non-zero, and $\sigma_{2}(U^{kn})=n\alpha$ for all $n\in\Z$.
\item Every $M\in\Gam$ satisfies $\varepsilon_{1}(M)=1$, that is, $M=U^{i}$ or $M=RU^{i}$ for
some $i\in\Z$.
\end{enumerate}
\end{lemma}

\begin{proof}
(a) The subgroup $\Gam\cap\langle U\rangle$ is the kernel of
$(\varepsilon_{1},\varepsilon_{2})\colon\Gam\to\{\pm1\}^{2}$, so its index in the infinite group
$\Gam$ is at most $4$. Hence it is a non-trivial subgroup of $\langle U\rangle$, that is,
$\langle U^{k}\rangle$ for a unique $k\ge1$. By \eqref{eq:split}, $\sigma_{2}$ is a homomorphism
on $\langle U^{k}\rangle$, so $\sigma_{2}(U^{kn})=n\alpha$. If $\alpha=0$, then $\sigma$ maps the
infinite set $\langle U^{k}\rangle$ into the finite set $\Z/m\oplus\{0\}$, which contradicts
the injectivity of $\sigma$.

(b) Suppose that $\varepsilon_{1}(M)=-1$. If $\varepsilon_{2}(M)=1$, then $M^{2}=I$ and
$MU^{k}M=U^{-k}$, so by \eqref{eq:split} we have $2\sigma_{2}(M)=\sigma_{2}(M^{2})=0$ and
\[
  -\alpha=\sigma_{2}(U^{-k})=\sigma_{2}(MU^{k}M)=2\sigma_{2}(M)+\alpha=\alpha .
\]
If $\varepsilon_{2}(M)=-1$, then $M=-U^{-\kappa(M)}$ commutes with $U^{k}$, and by
\eqref{eq:split}
\[
  \sigma_{2}(M)-\alpha=\sigma_{2}(MU^{k})=\sigma_{2}(U^{k}M)=\alpha+\sigma_{2}(M).
\]
In both cases $\alpha=0$, contrary to~(a).
\end{proof}

\begin{proposition}\label{prop:rank1gamma}
Let $A$ and $k$ be as in Lemma~\ref{lem:unipotent}. Then the following hold.
\begin{enumerate}[label=\textup{(\alph*)},leftmargin=*]
\item If $\Gam=\langle U^{k}\rangle$, then $m=1$ and $A\cong\mathrm{I}_{k}$.
\item If $\Gam\neq\langle U^{k}\rangle$, then $\Gam=\langle G,H\rangle$ with $G=U^{k}$ and
$H=RU^{j}$ for some $j\in\Z$. Moreover, the elements of $\Gam$ are the pairwise distinct
matrices $G^{n}=U^{kn}$ and $G^{n}H=RU^{j-kn}$ with $n\in\Z$, and $\Gam$ has the presentation
$\langle H,K\mid H^{2},K^{2}\rangle$, where $K=HG=RU^{j+k}$.
\end{enumerate}
Conversely, for every $k\ge1$ the brace $\mathrm{I}_{k}$ is \mbox{$\lambda$-homomorphic} and has
socle $\Z e_{1}$, and for all $k\ge1$ and $j\in\Z$ the group $\langle U^{k},RU^{j}\rangle$ has
the properties listed in~\textup{(b)}.
\end{proposition}

\begin{proof}
By Lemma~\ref{lem:unipotent}, $\langle U^{k}\rangle$ is the kernel of $\varepsilon_{2}$ on
$\Gam$, so it has index $1$ or $2$ in $\Gam$.

(a) If the index is $1$, then $\sigma_{2}$ is injective on $\Gam$ with image $\alpha\Z$, and
every $t\in\Z$ has exactly $m$ preimages. Hence $m=1$, $\alpha=\pm1$ and $\Qq=\Z$. As
$\sigma^{-I}=-\sigma$, we may take $\alpha=1$, and then $\lam_{a}=\sigma^{-1}(a_{2})=U^{ka_{2}}$,
so $A$ is $\mathrm{I}_{k}$.

(b) If the index is $2$, choose $H\in\Gam$ with $\varepsilon_{2}(H)=-1$. By
Lemma~\ref{lem:unipotent}(b), $H=RU^{j}$ for some $j\in\Z$, and $\Gam$ is the disjoint union of
$\langle G\rangle$ and $\langle G\rangle H$, where $G^{n}H=RU^{j-kn}$ by \eqref{eq:RU}. Every
element of $\langle y_{1},y_{2}\mid y_{1}^{2},y_{2}^{2}\rangle$ is $(y_{1}y_{2})^{n}$ or
$(y_{1}y_{2})^{n}y_{1}$ with $n\in\Z$. By \eqref{eq:RU}, $H^{2}=K^{2}=I$, so there is a
homomorphism from this group to $\Gam$ with $y_{1}\mapsto H$ and $y_{2}\mapsto K$. As $HK=G$, it
maps $(y_{1}y_{2})^{n}$ and $(y_{1}y_{2})^{n}y_{1}$ to $G^{n}$ and $G^{n}H$, so it is bijective.

For the converse, the argument in (b) applies to $\langle U^{k},RU^{j}\rangle$ for all $k$
and~$j$. Finally, $\langle U^{k}\rangle$ acts trivially on $\Z^{2}/\Z e_{1}\cong\Z$, and
$U^{kn}\mapsto n$ is a bijective cocycle. By Lemma~\ref{lem:socle}(b) and
Proposition~\ref{prop:lamhom}, $\lam_{a}=U^{ka_{2}}$ defines a \mbox{$\lambda$-homomorphic} brace with
socle $\Z e_{1}$.
\end{proof}

The braces $\mathrm{I}_{k}$ occur among the \mbox{$\lambda$-cyclic} braces of
\cite[Section~4]{BNY22}, and $\mathrm{I}_{1}$ is, up to a change of basis, the brace of
\cite[Example~3]{Rump-cofinite}.

\subsection{Cocycles and bijectivity}\label{subsec:cocycles1}

In this subsection and the next one we fix $k\ge1$, $j\in\Z$ and $m\ge1$, and we put
\[
  G=U^{k},\qquad H=RU^{j},\qquad K=HG=RU^{j+k},\qquad \Gam=\langle G,H\rangle .
\]
Every element of $\Gam$ fixes $e_{1}$, so $m\Z e_{1}$ is \mbox{$\Gam$-invariant}, and as in the proof
of Lemma~\ref{lem:setup1}(b) we identify $\Z^{2}/m\Z e_{1}$ with $\Qq=\Z/m\oplus\Z$, on which
$\Gam$ acts by \eqref{eq:Pact}, that is, for all $n\in\Z$,
\begin{equation}\label{eq:Hact}
  G^{n}(x,t)=(x+knt,\ t),\qquad H(x,t)=(x+jt,\ -t),\qquad K(x,t)=(x+(j+k)t,\ -t).
\end{equation}
A cocycle $\sigma=(\sigma_{1},\sigma_{2})\colon\Gam\to\Qq$ is described by the values
$\sigma(G)=(\xi,\alpha)$ and $\sigma(H)=(\eta,\beta)$, where $\xi,\eta\in\Z/m$ and
$\alpha,\beta\in\Z$. We call $(j;\ \xi,\alpha;\ \eta,\beta)$ the \emph{data} of $\sigma$.

\begin{lemma}\label{lem:cocycle1}
Let $\xi,\eta\in\Z/m$ and $\alpha,\beta\in\Z$. Then there is a cocycle $\sigma\colon\Gam\to\Qq$
with data $(j;\ \xi,\alpha;\ \eta,\beta)$ if and only if
\[
\textup{(C1)}\ \ 2\eta+j\beta\equiv0\pmod m,\qquad
\textup{(C2)}\ \ 2(\eta+\xi+j\alpha)+(j+k)(\beta-\alpha)\equiv0\pmod m .
\]
In this case $\sigma$ is unique, and for all $n\in\Z$
\begin{align*}
\sigma_{2}(G^{n})&=n\alpha, & \sigma_{1}(G^{n})&=n\xi+k\alpha\tri{n},\\
\sigma_{2}(G^{n}H)&=n\alpha+\beta, & \sigma_{1}(G^{n}H)&=n\xi+k\alpha\tri{n}+\eta+kn\beta .
\end{align*}
\end{lemma}

\begin{proof}
A cocycle with the given data has
$\sigma(K)=\sigma(H)+H\sigma(G)=(\eta+\xi+j\alpha,\ \beta-\alpha)$ by \eqref{eq:cocycle} and
\eqref{eq:Hact}, and conversely $\sigma(H)$ and $\sigma(K)$ determine $\sigma(G)=\sigma(HK)$.
By Lemma~\ref{lem:presentation} for the presentation $\langle H,K\mid H^{2},K^{2}\rangle$ of
Proposition~\ref{prop:rank1gamma}(b), these values extend to a cocycle if and only if
$(I+H)\sigma(H)=0$ and $(I+K)\sigma(K)=0$, and then the extension is unique. Since
$(I+H)(x,t)=(2x+jt,\ 0)$ and $(I+K)(x,t)=(2x+(j+k)t,\ 0)$, these conditions are (C1) and (C2).
By \eqref{eq:split} with $M=G$ and $N=G^{n}$, we have
$\sigma_{2}(G^{n+1})=\alpha+\sigma_{2}(G^{n})$ and
$\sigma_{1}(G^{n+1})=\xi+\sigma_{1}(G^{n})+k\sigma_{2}(G^{n})$. The stated values of
$\sigma(G^{n})$ vanish for $n=0$ and satisfy these recursions, because $\tri{n+1}-\tri{n}=n$, so
they are correct for all $n\in\Z$. Finally, \eqref{eq:split} with $M=G^{n}$ and $N=H$ gives
$\sigma(G^{n}H)$, as $\kappa(G^{n})=kn$.
\end{proof}

\begin{lemma}\label{lem:bij1}
Let $\sigma$ be as in Lemma~\ref{lem:cocycle1}. Then $\sigma$ is bijective if and only if
\textup{(a)} or \textup{(b)} holds:
\begin{enumerate}[label=\textup{(\alph*)},leftmargin=*]
\item $m=1$, $|\alpha|=2$ and $\beta$ is odd.
\item $m=2$, $|\alpha|=1$ and
\textup{(C3)}\ \ $\eta\equiv1+\beta\xi+k\tri{\alpha\beta}\pmod2$.
\end{enumerate}
In particular, if $\sigma$ is bijective, then $m\in\{1,2\}$.
\end{lemma}

\begin{proof}
By Lemma~\ref{lem:cocycle1}, the preimages of $t\in\Z$ under $\sigma_{2}$ are the elements
$G^{n}$ with $n\alpha=t$ and the elements $G^{n}H$ with $n\alpha+\beta=t$. If $\alpha=0$, then
$\sigma_{2}^{-1}(0)$ is infinite. Let $\alpha\neq0$. If $|\alpha|\ge3$, then some $t$ is
congruent neither to $0$ nor to $\beta$ modulo $\alpha$, and it has no preimage. If
$|\alpha|=2$, then every $t$ has exactly one preimage if $\beta$ is odd, and the odd $t$ have no
preimage if $\beta$ is even. If $|\alpha|=1$, then every $t$ has exactly two preimages. So every
$t$ has exactly $m$ preimages if and only if either $m=1$, $|\alpha|=2$ and $\beta$ is odd, which
gives (a), or $m=2$ and $|\alpha|=1$.

Let $m=2$ and $\alpha=\pm1$. The two preimages of $t$ are $G^{n}$ and $G^{n'}H$ with
$n=\alpha t$ and $n'=n-\alpha\beta$, so $\sigma$ is bijective if and only if
$\chi=\sigma_{1}(G^{n'}H)-\sigma_{1}(G^{n})$ is $1$ in $\Z/2$ for every $t$. Modulo $2$ we have
$\alpha\equiv1$, $\beta^{2}\equiv\beta$, $n'-n\equiv\beta$, $kn'\beta\equiv kn\beta+k\beta$ and,
by the identities for $\tri{\cdot}$,
\[
\tri{n'}-\tri{n}=\tri{-\alpha\beta}-n\alpha\beta=\tri{\alpha\beta}+\alpha\beta-n\alpha\beta
\equiv\tri{\alpha\beta}+\beta+n\beta .
\]
Hence
$\chi=(n'-n)\xi+k\alpha\bigl(\tri{n'}-\tri{n}\bigr)+\eta+kn'\beta\equiv\eta+\beta\xi+k\tri{\alpha\beta}$,
which does not depend on $t$, and $\chi\equiv1$ is (C3).
\end{proof}

\subsection{Normal forms}\label{subsec:normalforms}

By Lemmas~\ref{lem:socle}(b) and~\ref{lem:cocycle1}, a brace as in
Proposition~\ref{prop:rank1gamma}(b) is determined by $k$, $m$ and its data.

\begin{lemma}\label{lem:moves}
Let $A$ be as in Proposition~\ref{prop:rank1gamma}(b) with data
$(j;\ \xi,\alpha;\ \eta,\beta)$, and let $n,i\in\Z$. Then each row of the next table gives data
of a brace isomorphic to $A$ with the same $k$ and $m$.
\begin{center}\normalfont\small\renewcommand{\arraystretch}{1.3}
\begin{tabular}{@{}llccc@{}}
\toprule
Move & Operation & New $j$ & New $(\xi,\alpha)$ & New $(\eta,\beta)$\\
\midrule
(N1) & conjugate by $-I$ & $j$ & $(-\xi,\ -\alpha)$ & $(-\eta,\ -\beta)$\\
(N2) & replace $H$ by $G^{n}H$ & $j-kn$ & $(\xi,\ \alpha)$ &
  $(\eta+n\xi+k\alpha\tri{n}+kn\beta,\ \beta+n\alpha)$\\
(N3) & conjugate by $U^{i}$ & $j-2i$ & $(\xi+i\alpha,\ \alpha)$ & $(\eta+i\beta,\ \beta)$\\
(N4) & conjugate by $R$ & $-j$ & $(k\alpha-\xi,\ \alpha)$ & $(\eta,\ -\beta)$\\
\bottomrule
\end{tabular}
\end{center}
\end{lemma}

\begin{proof}
In (N1), (N3) and (N4) we conjugate the triple $(\Gam,m\Z e_{1},\sigma)$ by $T\in\Pp$, which
fixes $m\Z e_{1}$. By Lemma~\ref{lem:socle}(c) this gives an isomorphic brace with linear image
generated by $TGT^{-1}$ and $THT^{-1}$, and with $\sigma^{T}(TMT^{-1})=T\sigma(M)$, where $T$ acts
on $\Qq$ by \eqref{eq:Pact}. In (N1), $-I$ is central and acts as $-1$. In (N3),
$U^{i}GU^{-i}=G$ and $U^{i}HU^{-i}=RU^{j-2i}$ by \eqref{eq:RU}, and $U^{i}$ acts by
$(x,t)\mapsto(x+it,\ t)$. In (N4), $RGR=G^{-1}$ and $RHR=RU^{-j}$ by \eqref{eq:RU}, so the new
generators are $RG^{-1}R=G$ and $RU^{-j}$. Moreover, $R$ acts by $(x,t)\mapsto(x,-t)$, and
$\sigma(G^{-1})=(-\xi+k\alpha,\ -\alpha)$ by Lemma~\ref{lem:cocycle1} with $\tri{-1}=1$, so
$\sigma^{R}(G)=R\sigma(G^{-1})=(k\alpha-\xi,\ \alpha)$ and
$\sigma^{R}(RU^{-j})=R\sigma(H)=(\eta,\ -\beta)$. In (N2) the triple does not change, but $G$
and $G^{n}H=RU^{j-kn}$ also generate $\Gam$, so we may use $G^{n}H$ as the new $H$, and
$\sigma(G^{n}H)$ is given by Lemma~\ref{lem:cocycle1}.
\end{proof}

\begin{lemma}\label{lem:specialdata}
\leavevmode
\begin{enumerate}[label=\textup{(\alph*)},leftmargin=*]
\item Let $m=1$ and $j\in\Z$. Then the data $(j;\ 0,2;\ 0,1)$ satisfy \textup{(C1)},
\textup{(C2)} and Lemma~\ref{lem:bij1}(a). The brace they define has socle $\Z e_{1}$, and
$\lam_{a}$ is $U^{ka_{2}/2}$ for even $a_{2}$ and $U^{k(a_{2}-1)/2}RU^{j}$ for odd $a_{2}$. For
$j\in\{0,1\}$ this is the brace $\mathrm{II}_{k,j}$ of Table~\ref{tab:rank1}.
\item Let $m=2$, $j=k$ and $h\in\{0,1\}$. Then the data $(k;\ h,1;\ 1,0)$ satisfy
\textup{(C1)}, \textup{(C2)} and Lemma~\ref{lem:bij1}(b). They define $\mathrm{III}_{k,h}$ of
Table~\ref{tab:rank1}, with socle $2\Z e_{1}$ and linear image $\langle U^{k},R\rangle$.
\end{enumerate}
In particular, every entry of Table~\ref{tab:rank1} is a brace with socle of rank one.
\end{lemma}

\begin{proof}
Once the conditions are checked, Lemmas~\ref{lem:cocycle1}, \ref{lem:bij1}
and~\ref{lem:socle}(b) give a brace with linear image $\Gam$ and socle $m\Z e_{1}$, and
$\lam_{a}$ is the element $M\in\Gam$ with $\sigma(M)=(a_{1}\pmod m,\ a_{2})$.

(a) Modulo $1$ the conditions (C1) and (C2) are empty. By Lemma~\ref{lem:cocycle1},
$\sigma_{2}(G^{n})=2n$ and $\sigma_{2}(G^{n}H)=2n+1$, which gives $\lam_{a}$.

(b) Condition (C1) reads $2\equiv0\pmod2$, condition (C2) reads $2(1+h+k)-2k\equiv0\pmod2$,
and (C3) reads $1\equiv1$. Here $\Gam=\langle U^{k},RU^{k}\rangle=\langle U^{k},R\rangle$, since
$R=HG^{-1}$. By Lemma~\ref{lem:cocycle1},
$\sigma(G^{n})=\bigl(nh+k\tri{n},\ n\bigr)$ and
$\sigma(G^{n}H)=\bigl(nh+k\tri{n}+1,\ n\bigr)$. So $\lam_{a}=G^{a_{2}}=U^{ka_{2}}$ if
$a_{1}\equiv ha_{2}+k\tri{a_{2}}\pmod2$, and otherwise
$\lam_{a}=G^{a_{2}}H=U^{ka_{2}}RU^{k}=U^{k(a_{2}-1)}R$ by \eqref{eq:RU}.

The last statement follows from (a), (b) and Proposition~\ref{prop:rank1gamma}.
\end{proof}

\begin{proposition}\label{prop:normalforms}
Let $A$ be a brace as in Proposition~\ref{prop:rank1gamma}(b) with data
$(j;\ \xi,\alpha;\ \eta,\beta)$. Then $m\in\{1,2\}$, and the following hold.
\begin{enumerate}[label=\textup{(\alph*)},leftmargin=*]
\item If $m=1$ and $k$ is odd, then $A\cong\mathrm{II}_{k,0}$.
\item If $m=1$ and $k$ is even, then $A\cong\mathrm{II}_{k,j'}$, where $j'\in\{0,1\}$ and
$j'\equiv j\pmod2$.
\item If $m=2$, then $j-k(1-\alpha\beta)$ is even, and $A\cong\mathrm{III}_{k,h}$, where
$h\in\{0,1\}$ and
\[
h\equiv\xi+\tfrac12\bigl(j-k(1-\alpha\beta)\bigr)\pmod2 .
\]
\end{enumerate}
\end{proposition}

\begin{proof}
By Lemma~\ref{lem:bij1}, $m\in\{1,2\}$. We apply the moves of Lemma~\ref{lem:moves} until we
reach the data of Lemma~\ref{lem:specialdata}. The new data are again data of a brace, so
Lemmas~\ref{lem:cocycle1} and~\ref{lem:bij1} apply to them.

Let $m=1$. Then $\xi=\eta=0$, and $\alpha=\pm2$ and $\beta$ is odd by Lemma~\ref{lem:bij1}(a).
We write only $(j;\,\alpha;\,\beta)$. If $\alpha=-2$, then (N1) gives $(j;\,2;\,-\beta)$, so we
may assume $\alpha=2$. Then (N2) with $n=(1-\beta)/2$ gives $(j-kn;\,2;\,1)$, and (N3), which
changes $j$ by an arbitrary even number, gives $(j';\,2;\,1)$ with $j'\in\{0,1\}$. By
Lemma~\ref{lem:specialdata}(a), $A\cong\mathrm{II}_{k,j'}$. If $k$ is even, then all these moves
change $j$ by even numbers, so $j'\equiv j\pmod2$, which proves (b). If $k$ is odd and $j'=1$,
then (N4) turns $(1;\,2;\,1)$ into $(-1;\,2;\,-1)$, (N2) with $n=1$ turns this into
$(-1-k;\,2;\,1)$, and since $-1-k$ is even, (N3) gives $(0;\,2;\,1)$. So
$A\cong\mathrm{II}_{k,0}$, which proves (a).

Let $m=2$. Then $\alpha=\pm1$ by Lemma~\ref{lem:bij1}(b), and $-x=x$ for $x\in\Z/2$. If
$\alpha=-1$, then (N1) gives $(j;\ \xi,1;\ \eta,-\beta)$, so in both cases we reach
$(j;\ \xi,1;\ \eta,\beta_{1})$ with $\beta_{1}=\alpha\beta$. The move (N2) with $n=-\beta_{1}$
gives $(j_{2};\ \xi,1;\ \eta_{2},0)$ with $j_{2}=j+k\beta_{1}$ and some $\eta_{2}\in\Z/2$. For
these data, (C3) gives $\eta_{2}=1$, and (C2) reads $2(1+\xi+j_{2})-(j_{2}+k)\equiv0\pmod2$, that
is, $j_{2}\equiv k\pmod2$. So $i=(j_{2}-k)/2$ is an integer, and (N3) with this $i$ gives
$(k;\ \xi+i,1;\ 1,0)$. By Lemma~\ref{lem:specialdata}(b), $A\cong\mathrm{III}_{k,h}$ with
$h\equiv\xi+i\pmod2$. Here $2i=j_{2}-k=j-k(1-\alpha\beta)$, which proves (c).
\end{proof}

\subsection{Multiplicative groups and invariants}\label{subsec:invariants1}

For integers $\mu,\nu$ we consider the group
\[
  E_{\mu,\nu}=\langle z,y_{1},y_{2}\mid zy_{1}=y_{1}z,\ zy_{2}=y_{2}z,\ y_{1}^{2}=z^{\mu},\
  y_{2}^{2}=z^{\nu}\rangle .
\]

\begin{lemma}\label{lem:presA}
Let $A$ be a brace as in Proposition~\ref{prop:rank1gamma}(b), let $s=me_{1}$, so that
$\Soc(A)=\Z s$, and choose $b,b'\in\Z^{2}$ with $\lam_{b}=H$ and $\lam_{b'}=K$. Then
$b\circ b=\mu s$ and $b'\circ b'=\nu s$ for some $\mu,\nu\in\Z$, and the assignment $z\mapsto s$,
$y_{1}\mapsto b$, $y_{2}\mapsto b'$ defines an isomorphism $E_{\mu,\nu}\to A^{\circ}$.
\end{lemma}

\begin{proof}
Since $\lam_{b\circ b}=H^{2}=I$, the vector $b\circ b$ lies in $\Z s$, and similarly for
$b'$. Every element of $\Gam$ fixes $e_{1}$, so $a\circ s=a+s=s\circ a$ for all
$a$. Thus $s$ is central in $A^{\circ}$, and its \mbox{$n$-th} power in $A^{\circ}$ is $ns$. Hence the
relations of $E_{\mu,\nu}$ hold, and we obtain a homomorphism $\Phi\colon E_{\mu,\nu}\to
A^{\circ}$. The map $\lam\colon A^{\circ}\to\Gam$ is a surjective homomorphism with kernel
$\Z s$. The image of $\Phi$ contains $\Z s$, and its image under $\lam$ contains $H$ and $K$,
which generate $\Gam$, so $\Phi$ is onto. The quotient of $E_{\mu,\nu}$ by the central subgroup
$\langle z\rangle$ is $\langle y_{1},y_{2}\mid y_{1}^{2},y_{2}^{2}\rangle$, and $\lam\circ\Phi$
induces the isomorphism $y_{1}\mapsto H$, $y_{2}\mapsto K$ of this group onto $\Gam$ of
Proposition~\ref{prop:rank1gamma}(b). So $\Phi(w)=0$ implies $w=z^{n}$ with $ns=0$, so $w=1$.
\end{proof}

\begin{lemma}\label{lem:Pmn}
Let $\mu,\nu\in\Z$. Then $E_{\mu,\nu}\cong E_{\nu,\mu}$, and the following hold.
\begin{enumerate}[label=\textup{(\alph*)},leftmargin=*]
\item If $\mu$ and $\nu$ are even, then $E_{\mu,\nu}$ is isomorphic to $\wg{pm}$.
\item If $\mu$ and $\nu$ are odd, then $E_{\mu,\nu}$ is isomorphic to $\wg{pg}$.
\item If exactly one of $\mu$ and $\nu$ is odd, then $E_{\mu,\nu}$ is isomorphic to $\wg{cm}$.
\end{enumerate}
\end{lemma}

\begin{proof}
Replacing $y_{1}$ and $y_{2}$ by $y_{1}z^{-i_{1}}$ and $y_{2}z^{-i_{2}}$ shows
$E_{\mu,\nu}\cong E_{\mu-2i_{1},\nu-2i_{2}}$, and exchanging $y_{1}$ and $y_{2}$ shows
$E_{\mu,\nu}\cong E_{\nu,\mu}$. So it suffices to treat $E_{0,0}$, $E_{1,1}$ and $E_{1,0}$. For
$w\in\R^{2}$ let $\tau_{w}$ be the translation $v\mapsto v+w$, so that $M\tau_{w}=\tau_{Mw}M$
for every linear map $M$. As in the proof of Proposition~\ref{prop:rank1gamma}(b), every element
of $E_{\mu,\nu}$ is $(y_{1}y_{2})^{n}z^{i}$ or $(y_{1}y_{2})^{n}y_{1}z^{i}$ with $n,i\in\Z$.
Hence a homomorphism $\rho$ from $E_{\mu,\nu}$ to the affine group of $\R^{2}$ is injective if
$\rho(y_{1}y_{2})=\tau_{w}$ and $\rho(z)=\tau_{w'}$ with $w,w'$ linearly independent and the
linear part $M$ of $\rho(y_{1})$ is not $I$. In each case below the relations are checked
directly, and the image of $\rho$ is a wallpaper group with translation lattice $\Z^{2}$ and
point group $\{I,M\}$, which we identify by Proposition~\ref{prop:recognition}(b).

(a) Put $\rho(z)=\tau_{e_{1}}$, $\rho(y_{1})=R$ and $\rho(y_{2})=\tau_{e_{2}}R$. Then
$\rho(y_{1}y_{2})=\tau_{-e_{2}}$, the image is generated by $\tau_{e_{1}}$, $\tau_{e_{2}}$ and the
mirror $R$, and $\Z^{2}$ is the sum of the eigenlattices of $R$, so it is $\wg{pm}$.

(b) Put $\rho(z)=\tau_{e_{1}}$, $\rho(y_{1})=\tau_{e_{1}/2}R$ and
$\rho(y_{2})=\tau_{e_{1}/2}R\tau_{e_{2}}$. Then $\rho(y_{1})^{2}=\rho(y_{2})^{2}=\tau_{e_{1}}$ and
$\rho(y_{1}y_{2})=\tau_{e_{1}+e_{2}}$. The elements of the image with linear part $R$ are the maps
$v\mapsto Rv+w$ with $w\in\Z^{2}+\frac12e_{1}$, whose squares are the translations by
$(I+R)w=2w_{1}e_{1}\neq0$. So $R$ is not realised by a mirror, and the image is $\wg{pg}$.

(c) Put $\rho(z)=\tau_{e_{1}+e_{2}}$, $\rho(y_{1})=\tau_{e_{1}}W$ and $\rho(y_{2})=W$. Then
$\rho(y_{1})^{2}=\tau_{e_{1}+e_{2}}$ and $\rho(y_{1}y_{2})=\tau_{e_{1}}$, the image is generated
by $\tau_{e_{1}}$, $\tau_{e_{2}}$ and the mirror $W$, and the eigenlattices $\Z(1,1)$ and
$\Z(1,-1)$ of $W$ have the sum $\Lt{2}{1,1}\neq\Z^{2}$. So the image is $\wg{cm}$.
\end{proof}

\begin{proposition}\label{prop:groups1}
Let $A$ be one of the braces of Table~\ref{tab:rank1}. Then the multiplicative group $A^{\circ}$,
the subgroups $A^{2}$ and $\Fix(A)$, and the index $m(A)=\ind{\Fix(A)}{\Soc(A)}$ are given in
Tables~\ref{tab:rank1} and~\ref{tab:rank1inv}.
\end{proposition}

\begin{proof}
The brace $\mathrm{I}_{k}$ has $\lam_{a}=U^{ka_{2}}$, so for $a,c\in\Z^{2}$
\[
  a\circ c=(a_{1}+c_{1}+ka_{2}c_{2},\ a_{2}+c_{2}).
\]
By $\tri{a_{2}+c_{2}}=\tri{a_{2}}+\tri{c_{2}}+a_{2}c_{2}$, the bijection
$a\mapsto\bigl(a_{1}-k\tri{a_{2}},\ a_{2}\bigr)$ is an isomorphism $A^{\circ}\to\Z^{2}$, so
$A^{\circ}$ is $\wg{p1}$.

For the other braces we choose $b$ and $b'$ as in Lemma~\ref{lem:presA}, compute $\mu$ and
$\nu$ by $b\circ b=b+\lam_{b}b$, and apply Lemma~\ref{lem:Pmn}. The brace $\mathrm{II}_{k,j}$
has $s=e_{1}$, $H=RU^{j}$ and $K=RU^{j+k}$. By Table~\ref{tab:rank1} and \eqref{eq:RU},
$b=(0,1)$ has $\lam_{b}=RU^{j}=H$, and $b'=(0,-1)$ has $\lam_{b'}=U^{-k}RU^{j}=RU^{j+k}=K$. As
$U^{j}(0,1)=(j,1)$ and $U^{j+k}(0,-1)=(-j-k,-1)$,
\[
b\circ b=(0,1)+R(j,1)=js,\qquad b'\circ b'=(0,-1)+R(-j-k,-1)=(-j-k)s .
\]
So $\mu=j$ and $\nu=-j-k$. For $k$ odd and $j=0$ exactly one of them is odd, which gives
$\wg{cm}$. For $k$ even they are both even if $j=0$, which gives $\wg{pm}$, and both odd if
$j=1$, which gives $\wg{pg}$.

The brace $\mathrm{III}_{k,h}$ has $s=2e_{1}$, $H=RU^{k}$ and $K=RU^{2k}$. For $b=(1,0)$ the
condition in Table~\ref{tab:rank1} fails, so $\lam_{b}=U^{-k}R=RU^{k}=H$ and
$b\circ b=(1,0)+RU^{k}(1,0)=(2,0)=s$, that is, $\mu=1$. Let $b'=(r,-1)$ with $r\in\{0,1\}$ and
$r\equiv1+h+k\pmod2$. As $\tri{-1}=1$, the condition in Table~\ref{tab:rank1} for $b'$ is
$r\equiv h+k\pmod2$, which fails, so $\lam_{b'}=U^{-2k}R=RU^{2k}=K$ and
\[
b'\circ b'=(r,-1)+R(r-2k,-1)=(2r-2k,\ 0)=(r-k)s .
\]
So $\nu=r-k\equiv1+h\pmod2$. For $h=0$ both $\mu$ and $\nu$ are odd, which gives $\wg{pg}$, and
for $h=1$ exactly one of them is odd, which gives $\wg{cm}$.

By \eqref{eq:gens}, $A^{2}$ is generated by $(U^{k}-I)\Z^{2}=k\Z e_{1}$ and, for the braces of
Proposition~\ref{prop:rank1gamma}(b), by $(RU^{j}-I)\Z^{2}=\Z(j,-2)$. So $A^{2}=k\Z e_{1}$ for
$\mathrm{I}_{k}$. Otherwise $A^{2}=\Z(k,0)+\Z(j,-2)$, which has index $2k$. This is
$k\Z e_{1}\oplus2\Z e_{2}$ for $\mathrm{II}_{k,0}$ and for $\mathrm{III}_{k,h}$, where $j=k$. For
$\mathrm{II}_{k,1}$ both generators satisfy $2a_{1}+a_{2}\equiv0\pmod{2k}$, so
$A^{2}\subseteq\Lt{2k}{2,1}$, and equality holds as both subgroups have index $2k$. The vectors
fixed by $U^{k}$ form $\Z e_{1}$, and every element of $\Gam$ fixes $e_{1}$. So
$\Fix(A)=\Z e_{1}$ and $m(A)=\ind{\Z e_{1}}{\Soc(A)}$, which is $1$ for $\mathrm{I}_{k}$ and
$\mathrm{II}_{k,j}$ and $2$ for $\mathrm{III}_{k,h}$.
\end{proof}

\paragraph{Algorithm B.}
Let $A$ be a brace on $\Z^{2}$ with $\rk\Soc(A)=1$. Conjugate its triple $(\Gam,L,\sigma)$ so
that $L=m\Z e_{1}$ and $\Gam\le\Pp$, and find $k$ with $\Gam\cap\langle U\rangle=\langle
U^{k}\rangle$. If $\Gam=\langle U^{k}\rangle$, then $A\cong\mathrm{I}_{k}$. Otherwise choose
$H=RU^{j}\in\Gam$, read off $\sigma(U^{k})=(\xi,\alpha)$ and $\sigma(H)=(\eta,\beta)$, and apply
Proposition~\ref{prop:normalforms}.

\subsection{\texorpdfstring{Proofs of Theorems~\ref{thm:B} and~\ref{thm:C} and Corollary~\ref{cor:D}}{Proofs of Theorems B and C and Corollary D}}\label{subsec:proofBC}

\begin{proof}[Proof of Theorems~\ref{thm:B} and~\ref{thm:C}]
By Propositions~\ref{prop:rank1gamma} and~\ref{prop:normalforms}, every brace with socle of
rank one is isomorphic to an entry of Table~\ref{tab:rank1}, and by Lemma~\ref{lem:specialdata}
every entry is such a brace. By Propositions~\ref{prop:rank1gamma} and~\ref{prop:groups1}, the
linear image of an entry is $\langle U^{k}\rangle\cong\Z$ or $\langle U^{k},RU^{j}\rangle\cong\Dinf$,
and its socle lies in its fixator $\Z e_{1}$. These properties and $m(A)$, $k(A)$ and the
isomorphism types of $\Gam_{A}$ and $A^{\circ}$ are isomorphism invariants, so the first
statement of Theorem~\ref{thm:C} holds for every brace with socle of rank one. By
Proposition~\ref{prop:groups1}, the invariants take the values in Table~\ref{tab:rank1inv},
where $k(A)=k$ because $\ind{\Z e_{1}}{k\Z e_{1}}=k$ and $\frac12\cdot2k=k$. These values
separate the entries: $\Gam_{A}$ and $m(A)$ separate the three families, $k(A)$ is the parameter
$k$, and within $\mathrm{II}_{k,j}$ for even $k$ and within $\mathrm{III}_{k,h}$ the
multiplicative group determines $j$ and $h$, respectively, as $\wg{pm}$, $\wg{pg}$ and $\wg{cm}$
are pairwise non-isomorphic. Hence distinct entries are non-isomorphic, which proves
Theorem~\ref{thm:B}, and braces with the same invariants are isomorphic to the same entry, which
proves Theorem~\ref{thm:C}.
\end{proof}

\begin{proof}[Proof of Corollary~\ref{cor:D}]
(a) By Theorem~\ref{thm:A}, $A$ is isomorphic to one of $\C{1},\dots,\C{16}$, whose
multiplicative groups are given by Proposition~\ref{prop:groups2}, and the list and the
multiplicities are read off from Table~\ref{tab:rank2}. In particular, $\wg{p6}$, $\wg{p3m1}$,
$\wg{p31m}$ and $\wg{p6m}$ do not occur, since by Lemma~\ref{lem:sublattices} and Step~6 of
the proof of Theorem~\ref{thm:A} no brace has linear image $C_{6}$, $D_{3}^{\pm}$ or $D_{6}$,
and $\wg{p4m}$ does not occur, since the only brace with linear image
$D_{4}$ has group $\wg{p4g}$. (b) By Theorem~\ref{thm:B}, $A$ is isomorphic to a brace of
Table~\ref{tab:rank1}, and Proposition~\ref{prop:groups1} gives its multiplicative group.
\end{proof}

\section{\texorpdfstring{\mbox{$\lambda$-homomorphic} braces}{Lambda-homomorphic braces}}\label{sec:lamhom}

In this section we prove Corollary~\ref{cor:E} and determine the braces defined by each case of
Theorem~\ref{thm:NN}.

\begin{proposition}\label{prop:dictionary}
Let $A$ be the brace defined by \eqref{eq:NNlaw} for a pair $(\varphi,\psi)$ from one of the
cases of Theorem~\ref{thm:NN}. Then $A$ is isomorphic to one of the braces in the last column of
the row of Table~\ref{tab:dictionary} that contains this case. Moreover, each case gives all
the braces of its row.
\end{proposition}

\begin{table}[htbp]
\centering\tabsetup
\begin{tabular}{@{}lll@{}}
\toprule
Cases of Theorem~\ref{thm:NN} & $\Gam_{A}=\langle\varphi,\psi\rangle$ & Braces\\
\midrule
(1.1) & $\{I\}$ or $\{\pm I\}$ & $\C{1}$, $\C{2}$\\
(1.2) & $\{I\}$ if $d=0$;\ \ $\sim\langle U^{|d|}\rangle$ if $d\neq0$ & $\C{1}$;\ \ $\mathrm{I}_{|d|}$\\
(1.3), (1.4), (1.5), (1.6) & $\sim C_{3}$ & $\C{7}$\\
(2.1), (3.1), (4.1) & $\sim\langle R\rangle$ or $\sim\langle W\rangle$ & $\C{3}$, $\C{4}$, $\C{5}$, $\C{6}$\\
(2.2), (3.2), (4.2) & $\sim\Vd$ & $\C{8}$, $\C{9}$, $\C{10}$, $\C{11}$\\
\bottomrule
\end{tabular}
\caption{The braces defined by the cases of Theorem~\ref{thm:NN}.}
\label{tab:dictionary}
\end{table}

\begin{proof}
For a brace $A$ as in the statement we have $\lam_{a}=\varphi^{a_{1}}\psi^{a_{2}}$ and
$\Gam=\Gam_{A}=\langle\varphi,\psi\rangle$. By the
Cayley--Hamilton identity $M^{2}-(\tr M)M+(\det M)I=0$, a matrix $M\in\GL_{2}(\Z)$ with
$\det M=1$ and $\tr M=-1$ satisfies $M^{2}+M+I=0$, so it has order $3$, and a matrix with
$\det M=-1$ and $\tr M=0$ satisfies $M^{2}=I$ and $M\neq\pm I$, so it is a reflection.

\emph{Step~1.} We prove the second column of Table~\ref{tab:dictionary} and show that each row
gives only braces from its last column. If $\Gam$ is finite, then $A$ has socle of rank two by
Lemma~\ref{lem:socle}(a), so by Corollary~\ref{cor:cofinitelamhom} it is one of
$\C{1},\dots,\C{11}$, namely one whose linear image in Table~\ref{tab:rank2} is conjugate to
$\Gam$.
\begin{itemize}[leftmargin=*]
\item (1.1): $\Gam$ is $\{I\}$ or $\{\pm I\}$, and $A$ is $\C{1}$ or $\C{2}$.
\item \mbox{(1.3)--(1.6)}: $\Gam$ is generated by one matrix of determinant $1$ and trace $-1$, so
$|\Gam|=3$. All subgroups of order $3$ of $\GL_{2}(\Z)$ are conjugate to $C_{3}$, so
$A\cong\C{7}$.
\item (2.1), (3.1), (4.1): $\Gam$ is generated by a reflection, so $\Gam\sim\langle R\rangle$ or
$\Gam\sim\langle W\rangle$ by Lemma~\ref{lem:reflections}, and $A$ is one of
$\C{3},\dots,\C{6}$.
\item (2.2), (3.2), (4.2): $\Gam=\{\pm I,\pm M\}$, where $M$ is $\psi$, $\varphi$ and $\varphi$,
respectively, and $M$ is a reflection with $M\equiv I\pmod2$. So $M\sim R$ by
Lemma~\ref{lem:reflections}, $\Gam\sim\Vd$, and $A$ is one of $\C{8},\dots,\C{11}$.
\item (1.2): if $d=0$, then $(\varphi,\psi)=(I,I)$ and $A=\C{1}$. Let $d\neq0$. Then
$B-I=\begin{psmallmatrix*}[r]q\\-p\end{psmallmatrix*}\begin{psmallmatrix*}[r]p&q\end{psmallmatrix*}$, so
$(B-I)^{2}=0$, $B^{n}=I+n(B-I)$ for $n\in\Z$, $(B-I)a=(pa_{1}+qa_{2})(q,-p)$ and
$\lam_{a}=B^{d(pa_{1}+qa_{2})}$. As $\gcd(p,q)=1$, we get $\Gam=\langle B^{d}\rangle\cong\Z$,
$\Soc(A)=\Z(q,-p)$ and, by \eqref{eq:gens}, $A^{2}=d\Z(q,-p)$. So $A$ has socle of rank one and
cyclic linear image. As the groups in Proposition~\ref{prop:rank1gamma}(b) are not cyclic,
$A\cong\mathrm{I}_{k}$ by Proposition~\ref{prop:rank1gamma}, where $k=k(A)=|d|$ by
Table~\ref{tab:rank1inv}.
\end{itemize}

\emph{Step~2.} We show that every case gives all the braces of its row. Case~(1.1) contains
$(I,I)$ and $(I,-I)$, which give $\C{1}$ and $\C{2}$. Case~(1.2) gives $\C{1}$ for $d=0$, and for
$(d,p,q)=(k,0,1)$ it gives the pair $(I,U^{k})$, that is, $\mathrm{I}_{k}$. The cases
(1.3), (1.4), (1.5) and (1.6) contain the pairs
$\bigl(I,\begin{psmallmatrix*}[r]1&1\\-3&-2\end{psmallmatrix*}\bigr)$,
$\bigl(\begin{psmallmatrix*}[r]1&-3\\1&-2\end{psmallmatrix*},I\bigr)$, $(\Om,\Om)$ and
$\bigl(\begin{psmallmatrix*}[r]0&1\\-1&-1\end{psmallmatrix*},
\begin{psmallmatrix*}[r]-1&-1\\1&0\end{psmallmatrix*}\bigr)$, respectively, and by Step~1 each of their pairs gives $\C{7}$. In the remaining cases we use that, by \eqref{eq:iso}, the isomorphism
$a\mapsto Ta$ turns the brace given by $\lam_{a}$ into the brace given by
$\lam'_{b}=T\lam_{T^{-1}b}T^{-1}$. Let
\[
P_{1}=\begin{psmallmatrix*}[r]1&0\\-1&1\end{psmallmatrix*},\qquad
P_{2}=\begin{psmallmatrix*}[r]1&0\\1&1\end{psmallmatrix*},\qquad
P_{3}=\begin{psmallmatrix*}[r]-1&1\\1&0\end{psmallmatrix*},\qquad
P_{4}=\begin{psmallmatrix*}[r]0&1\\1&1\end{psmallmatrix*}.
\]

Case~(2.1) contains the pairs $(I,\psi)$ with $\psi$ equal to $R$, $-R$,
$\begin{psmallmatrix*}[r]1&0\\2&-1\end{psmallmatrix*}$ and $RU$. For $T$ equal to $I$, $W$,
$P_{1}$ and $P_{2}$, respectively, we have $T\psi T^{-1}=R$, $R$, $R$ and $W$, and the brace
$\lam_{a}=\psi^{a_{2}}$ is turned into $\lam'_{b}=(T\psi T^{-1})^{c_{2}}$ with $c=T^{-1}b$, that
is, into $R^{b_{2}}$, $R^{b_{1}}$, $R^{b_{1}+b_{2}}$ and $W^{b_{2}-b_{1}}=W^{b_{1}+b_{2}}$. These
are the braces $\C{4}$, $\C{3}$, $\C{5}$ and $\C{6}$. Case~(2.2) contains the pairs
$(-I,T^{-1}RT)$ for $T$ equal to $I$, $W$, $P_{3}$ and $P_{1}$. The brace
$\lam_{a}=(-I)^{a_{1}}(T^{-1}RT)^{a_{2}}$ is turned into $\lam'_{b}=(-I)^{c_{1}}R^{c_{2}}$ with
$c=T^{-1}b$, which is $b$, $(b_{2},b_{1})$, $(b_{2},b_{1}+b_{2})$ and $(b_{1},b_{1}+b_{2})$,
respectively. So we obtain $(-I)^{b_{1}}R^{b_{2}}$, $R^{b_{1}}(-I)^{b_{2}}$,
$R^{b_{1}}(-R)^{b_{2}}$ and $(-R)^{b_{1}}R^{b_{2}}$, that is, the braces $\C{8}$, $\C{9}$,
$\C{10}$ and $\C{11}$.

Finally, the cases~(3.1), (3.2), (4.1) and (4.2) give the same braces as (2.1), (2.2), (2.1) and
(2.2), respectively. Indeed, let $T$ be $W$, $W$, $P_{2}$ and $P_{4}$, respectively. Then $Ta$ is
$(a_{2},a_{1})$, $(a_{2},a_{1})$, $(a_{1},a_{1}+a_{2})$ and $(a_{2},a_{1}+a_{2})$, so the
isomorphism $a\mapsto Ta$ turns the brace of $(\varphi,I)$, $(\varphi,-I)$, $(\varphi,\varphi)$
and $(\varphi,-\varphi)$, given by $\lam_{a}=\varphi^{a_{1}}$, $(-I)^{a_{2}}\varphi^{a_{1}}$,
$\varphi^{a_{1}+a_{2}}$ and $(-I)^{a_{2}}\varphi^{a_{1}+a_{2}}$, into the brace of $(I,T\varphi T^{-1})$,
$(-I,T\varphi T^{-1})$, $(I,T\varphi T^{-1})$ and $(-I,T\varphi T^{-1})$, respectively.
Conjugation preserves trace, determinant and the congruence $\varphi\equiv I\pmod2$, conjugation
by $W$ exchanges the rows and the columns, and modulo $2$ conjugation by $P_{2}$ maps $I$ and $W$
to $I$ and $\begin{psmallmatrix*}[r]1&1\\0&1\end{psmallmatrix*}$, the two matrices of the form
$\begin{psmallmatrix*}[r]1&*\\0&1\end{psmallmatrix*}$. Hence $\varphi\mapsto T\varphi T^{-1}$ is a
bijection between the pairs of each of these cases and the pairs of (2.1) or (2.2), and the
corresponding braces are isomorphic.
\end{proof}

\begin{proof}[Proof of Corollary~\ref{cor:E}]
For finite $\Gam_{A}$ the first statement is Corollary~\ref{cor:cofinitelamhom}. Now let $A$ be
\mbox{$\lambda$-homomorphic} with $\Gam_{A}$ infinite. By Proposition~\ref{prop:lamhom},
$(M-I)\Z^{2}\subseteq\Soc(A)$ for all $M\in\Gam_{A}$. As $\Gam_{A}\neq\{I\}$, this gives
$\Soc(A)\neq0$, and $\rk\Soc(A)=1$ by Lemma~\ref{lem:socle}(a). The condition in
Proposition~\ref{prop:lamhom}(ii) is invariant under conjugation, so we may assume the set-up of
Lemma~\ref{lem:setup1}. For the braces as in Proposition~\ref{prop:rank1gamma}(b), $H$ acts on
$\Qq$ by $(x,t)\mapsto(x+jt,\ -t)$, which is not trivial. So
Proposition~\ref{prop:rank1gamma}(a) applies, and $A\cong\mathrm{I}_{k}$. Conversely,
$\mathrm{I}_{k}$ is \mbox{$\lambda$-homomorphic} by Proposition~\ref{prop:rank1gamma}. Finally, the
linear images of $\C{1},\dots,\C{7}$ and $\mathrm{I}_{k}$ are cyclic, and $\Vd$ is not.
\end{proof}

\section{Declaration on the use of artificial intelligence}

During the preparation of this paper the authors used artificial intelligence for the following
auxiliary tasks: language editing, restructuring and shortening the exposition, checking notation, references and routine computations, and LaTeX typesetting. The
mathematical results and their proofs are due to the authors, who checked all AI-assisted text
and take full responsibility for the content of the paper.

\bigskip
{\small
\noindent\textbf{Authors' information}

\medskip

\noindent
Baojun Li\\
School of Mathematics and Statistics, Nantong University, Jiangsu 226019, P.~R.~China\\
libj0618@outlook.com

~\\
Timur Nasybullov\\
School of Mathematics and Statistics, Nantong University, Jiangsu 226019, P.~R.~China\\
Novosibirsk State University, Pirogova 1, 630090 Novosibirsk, Russia\\
Sobolev Institute of Mathematics, Acad.~Koptyug avenue 4, 630090 Novosibirsk, Russia\\
timur.nasybullov@mail.ru

~\\
Igor Novikov\\
Novosibirsk State University, Pirogova 1, 630090 Novosibirsk, Russia\\
i.novikov1@g.nsu.ru
}


{\small
\begin{thebibliography}{99}

\bibitem{AB20}
E.~Acri, M.~Bonatto, Skew braces of size $pq$, Comm.\ Algebra, V.~48, N.~5, 2020, 1872--1881.

\bibitem{AB22}
E.~Acri, M.~Bonatto, Skew braces of size $p^{2}q$ II: non-abelian type, J.~Algebra Appl., V.~21, N.~3, 2022, 2250062.

\bibitem{Bachiller}
D.~Bachiller, Classification of braces of order $p^{3}$, J.~Pure Appl.\ Algebra, V.~219, 2015, 3568--3603.

\bibitem{Bachiller16}
D.~Bachiller, Counterexample to a conjecture about braces, J.~Algebra, V.~453, 2016, 160--176.

\bibitem{BBER22}
A.~Ballester-Bolinches, R.~Esteban-Romero, Triply factorised groups and the structure of skew left braces, Commun.\ Math.\ Stat., V.~10, 2022, 353--370.

\bibitem{BG22}
V.~G.~Bardakov, V.~Gubarev, Rota--Baxter groups, skew left braces, and the Yang--Baxter equation, J.~Algebra, V.~596, 2022, 328--351.

\bibitem{BN-AL20}
V.~Bardakov, T.~Nasybullov, Multi-switches, representations of virtual braids, and invariants of virtual links, Algebra Logic, V.~59, N.~4, 2020, 341--345.

\bibitem{BN-knots}
V.~Bardakov, T.~Nasybullov, Multi-switches and virtual knot invariants, Topology Appl., V.~293, 2021, 107552.

\bibitem{BN-braids}
V.~Bardakov, T.~Nasybullov, Multi-switches and representations of braid groups, J.~Algebra Appl., V.~23, N.~3, 2024, 2430003.

\bibitem{BNY20}
V.~G.~Bardakov, M.~V.~Neshchadim, M.~K.~Yadav, Computing skew left braces of small orders, Internat.\ J.\ Algebra Comput., V.~30, N.~4, 2020, 839--851.

\bibitem{BNY22}
V.~G.~Bardakov, M.~V.~Neshchadim, M.~K.~Yadav, On \mbox{$\lambda$-homomorphic} skew braces, J.~Pure Appl.\ Algebra, V.~226, N.~6, 2022, 106961.

\bibitem{Baxter}
R.~J.~Baxter, Partition function of the eight-vertex lattice model, Ann.\ Physics, V.~70, 1972, 193--228.

\bibitem{Bieberbach2}
L.~Bieberbach, \"Uber die Bewegungsgruppen der Euklidischen R\"aume (Zweite Abhandlung), Math.\ Ann., V.~72, 1912, 400--412.

\bibitem{BBNWZ}
H.~Brown, R.~B\"ulow, J.~Neub\"user, H.~Wondratschek, H.~Zassenhaus, Crystallographic Groups of Four-Dimensional Space, Wiley, New York, 1978.

\bibitem{Brown}
K.~S.~Brown, Cohomology of Groups, Graduate Texts in Mathematics 87, Springer, New York, 1982.

\bibitem{Byott15}
N.~P.~Byott, Solubility criteria for Hopf--Galois structures, New York J.\ Math., V.~21, 2015, 883--903.

\bibitem{CS23}
A.~Caranti, L.~Stefanello, Skew braces from Rota--Baxter operators: a cohomological characterisation and some examples, Ann.\ Mat.\ Pura Appl.\ (4), V.~202, N.~1, 2023, 1--13.

\bibitem{Cedo-survey}
F.~Ced\'o, Left braces: solutions of the Yang--Baxter equation, Adv.\ Group Theory Appl., V.~5, 2018, 33--90.

\bibitem{CJO}
F.~Ced\'o, E.~Jespers, J.~Okni\'nski, Braces and the Yang--Baxter equation, Comm.\ Math.\ Phys., V.~327, 2014, 101--116.

\bibitem{CSV19}
F.~Ced\'o, A.~Smoktunowicz, L.~Vendramin, Skew left braces of nilpotent type, Proc.\ Lond.\ Math.\ Soc.\ (3), V.~118, N.~6, 2019, 1367--1392.

\bibitem{CN}
M.~Chang, S.~Nelson, Skew brace enhancements and virtual links, Commun.\ Korean Math.\ Soc., V.~39, N.~1, 2024, 247--257.

\bibitem{Childs18}
L.~N.~Childs, Skew braces and the Galois correspondence for Hopf Galois structures, J.~Algebra, V.~511, 2018, 270--291.

\bibitem{CBGS}
J.~H.~Conway, H.~Burgiel, C.~Goodman-Strauss, The Symmetries of Things, A K Peters, 2008.

\bibitem{CoxeterMoser}
H.~S.~M.~Coxeter, W.~O.~J.~Moser, Generators and Relations for Discrete Groups, Ergebnisse der Mathematik 14, Springer, Berlin, 1957.

\bibitem{Drinfeld}
V.~G.~Drinfeld, On some unsolved problems in quantum group theory, in: Quantum Groups (Leningrad, 1990), Lecture Notes in Math.\ 1510, Springer, Berlin, 1992, 1--8.

\bibitem{ESS}
P.~Etingof, T.~Schedler, A.~Soloviev, Set-theoretical solutions to the quantum Yang--Baxter equation, Duke Math.\ J., V.~100, 1999, 169--209.

\bibitem{Fedorov}
E.~S.~Fedoroff, Regul\"are Plan- und Raumtheilung, Abh.\ Bayer.\ Akad.\ Wiss.\ II.~Kl., V.~20, 1900, 465--588.

\bibitem{GIVdB}
T.~Gateva-Ivanova, M.~Van den Bergh, Semigroups of \mbox{$I$-type}, J.~Algebra, V.~206, 1998, 97--112.

\bibitem{GN21}
I.~Gorshkov, T.~Nasybullov, Finite skew braces with solvable additive group, J.~Algebra, V.~574, 2021, 172--183.

\bibitem{GV}
L.~Guarnieri, L.~Vendramin, Skew braces and the Yang--Baxter equation, Math.\ Comp., V.~86, 2017, 2519--2534.

\bibitem{HSY26}
A.~Hanaki, Y.~Sakata, H.~Yoshino, Classification of skew left braces with additive group isomorphic to the infinite dihedral group, arXiv:2606.29641.

\bibitem{JKVV19}
E.~Jespers, \L.~Kubat, A.~Van Antwerpen, L.~Vendramin, Factorizations of skew braces, Math.\ Ann., V.~375, 2019, 1649--1663.

\bibitem{JVV23}
E.~Jespers, A.~Van Antwerpen, L.~Vendramin, Nilpotency of skew braces and multipermutation solutions of the Yang--Baxter equation, Commun.\ Contemp.\ Math., V.~25, N.~9, 2023, 2250064.

\bibitem{KSV21}
A.~Konovalov, A.~Smoktunowicz, L.~Vendramin, On skew braces and their ideals, Exp.\ Math., V.~30, N.~1, 2021, 95--104.

\bibitem{LV19}
V.~Lebed, L.~Vendramin, On structure groups of set-theoretic solutions to the Yang--Baxter equation, Proc.\ Edinb.\ Math.\ Soc.\ (2), V.~62, 2019, 683--717.

\bibitem{LNZ25}
B.~Li, T.~Nasybullov, V.~Zadvornov, Comparison of addition and multiplication in a skew brace, arXiv:2511.22322.

\bibitem{LYZ}
J.-H.~Lu, M.~Yan, Y.-C.~Zhu, On the set-theoretical Yang--Baxter equation, Duke Math.\ J., V.~104, 2000, 1--18.

\bibitem{LSZ26}
R.~Lutowski, A.~Szczepa\'nski, A.~Zamojska-Dzienio, Cofinite integral braces and crystallographic groups, arXiv:2610.32352.

\bibitem{Nasybullov19}
T.~Nasybullov, Connections between properties of the additive and the multiplicative groups of a two-sided skew brace, J.~Algebra, V.~540, 2019, 156--167.

\bibitem{NN25}
T.~Nasybullov, I.~Novikov, Classification of \mbox{$\lambda$-homomorphic} braces on $\mathbb Z^{2}$, Comm.\ Algebra, V.~53, N.~11, 2025, 4695--4709.

\bibitem{NZ19}
K.~Nejabati Zenouz, Skew braces and Hopf--Galois structures of Heisenberg type, J.~Algebra, V.~524, 2019, 187--225.

\bibitem{Rump-radical}
W.~Rump, Braces, radical rings, and the quantum Yang--Baxter equation, J.~Algebra, V.~307, 2007, 153--170.

\bibitem{Rump-cyclic}
W.~Rump, Classification of cyclic braces, J.~Pure Appl.\ Algebra, V.~209, 2007, 671--685.

\bibitem{Rump-cyclicII}
W.~Rump, Classification of cyclic braces, II, Trans.\ Amer.\ Math.\ Soc., V.~372, 2019, 305--328.

\bibitem{Rump-cofinite}
W.~Rump, Cofinite integral braces and flat manifolds, J.~Algebra, V.~649, 2024, 273--301.

\bibitem{Rump-noncofinite}
W.~Rump, Non-cofinite two-dimensional integral braces, Adv.\ Geom., V.~26, N.~4, 2026, 515--534.

\bibitem{Schattschneider}
D.~Schattschneider, The plane symmetry groups: their recognition and notation, Amer.\ Math.\ Monthly, V.~85, 1978, 439--450.

\bibitem{Smoktunowicz18}
A.~Smoktunowicz, On Engel groups, nilpotent groups, rings, braces and the Yang--Baxter equation, Trans.\ Amer.\ Math.\ Soc., V.~370, 2018, 6535--6564.

\bibitem{SV18}
A.~Smoktunowicz, L.~Vendramin, On skew braces (with an appendix by N.~Byott and L.~Vendramin), J.~Comb.\ Algebra, V.~2, 2018, 47--86.

\bibitem{Soloviev}
A.~Soloviev, Non-unitary set-theoretical solutions to the quantum Yang--Baxter equation, Math.\ Res.\ Lett., V.~7, 2000, 577--596.

\bibitem{ST23}
L.~Stefanello, S.~Trappeniers, On the connection between Hopf--Galois structures and skew braces, Bull.\ Lond.\ Math.\ Soc., V.~55, 2023, 1726--1748.

\bibitem{ST23b}
L.~Stefanello, S.~Trappeniers, On bi-skew braces and brace blocks, J.~Pure Appl.\ Algebra, V.~227, N.~5, 2023, 107295.

\bibitem{Vendramin-problems}
L.~Vendramin, Problems on skew left braces, Adv.\ Group Theory Appl., V.~7, 2019, 15--37.

\bibitem{Vendramin-survey}
L.~Vendramin, Skew braces: a brief survey, in: Geometric Methods in Physics XL, Trends in Mathematics, Birkh\"auser, Cham, 2024, 153--175.

\bibitem{Yang}
C.~N.~Yang, Some exact results for the many-body problem in one dimension with repulsive delta-function interaction, Phys.\ Rev.\ Lett., V.~19, 1967, 1312--1315.
\end{thebibliography}
}
\end{document}